\documentclass[12pt,reqno]{amsart}
\usepackage{amsmath,amsfonts,amsthm,amssymb,amscd, dsfont,tipa,mathtools,listings, rotating, multirow, bbm}
\usepackage{color}
\usepackage{comment}
\usepackage{seqsplit}
\usepackage{enumitem}
\usepackage{soul}
\usepackage{mathrsfs}
\usepackage[titletoc,title]{appendix}
\usepackage{tikz-cd}
\usepackage{lineno}
\usepackage{lipsum}

\usepackage{constants}
\newconstantfamily{abcon}{symbol=c}
\usepackage{xurl}
\usepackage{hyperref}
\newtheorem{thm}{Theorem}[section]

\newtheorem{cor}[thm]{Corollary}
\newtheorem{lem}[thm]{Lemma}

\theoremstyle{remark}
\newtheorem*{rek}{Remark}

\usepackage{xcolor}

\makeatletter
\let\@wraptoccontribs\wraptoccontribs
\makeatother
\usepackage{autonum}
\numberwithin{equation}{section}

\title{Large Values of the Derivatives of Dirichlet $L$-Functions at Their Zeros}

\author[J. Dell]{Justine Dell}
\address{Justine Dell: Department of Mathematics, University of California San Diego, 9500 Gilman Drive, La Jolla, CA, 92093-0112, USA}
\email{jsdell@ucsd.edu}

\author[A. Malik]{Amita Malik}
\address{Amita Malik: Department of Mathematics, The Pennsylvania State University,
107 McAllister Building
University Park, State College, PA, 16802, USA}
\email{amita.malik@psu.edu}

\author[A. Vatwani]{Akshaa Vatwani}
\address{Akshaa Vatwani:  Department of Mathematics,  Indian Institute of Technology Gandhinagar, Palaj, Gandhinagar, Gujarat, 382355, India}
\email{akshaa.vatwani@iitgn.ac.in}

\author[N. Wattanawanichkul]{Nawapan Wattanawanichkul}
\address{Nawapan Wattanawanichkul: Department of Mathematics, University of Virginia, Kerchof Hall, 141 Cabell Dr, Charlottesville, VA, 22903, USA}
\email{anm6cs@virginia.edu}


\begin{document}

\begin{abstract}
Let $\chi$ be a primitive Dirichlet character of conductor $q\ge 1$. We study the maximum of $|L'(\rho,\chi)|$ over nontrivial zeros $\rho$ of $L(s,\chi)$ with $T\le\Im(\rho)\le 2T$. Assuming the Riemann hypothesis for $L(s,\chi)$, we use a character-twisted resonator to bound the logarithm of this maximum from below. The classical zero-free region and Siegel's theorem give a lower bound of order $(\log T)^{1/4}/\sqrt{\log\log T}$, uniformly for $q\le(\log T)^A$ with $A>0$ fixed.
If, for a fixed $0<\delta\le 1/2$, every primitive Dirichlet $L$-function is zero-free in $\Re(s)>1-\delta$, we obtain a lower bound of order $\sqrt{\log T/\log\log T}$, uniformly for $q\le T^{\delta/2}$.
\end{abstract}
\maketitle

%\tableofcontents
\section{Introduction}

Let $\chi$ be a primitive Dirichlet character of conductor $q$, and let $L(s,\chi)$ denote the associated Dirichlet $L$-function. For the trivial character, this is the Riemann zeta function $\zeta(s)$. In this paper, we are interested in large values of $|L'(\rho,\chi)|$ at nontrivial zeros $\rho$ of $L(s,\chi)$. Under the Riemann hypothesis (RH) for $L(s,\chi)$, these zeros lie on the critical line $\Re(s)=1/2$. Our goal is to bound
\begin{equation}
\max_{\substack{L(\rho,\chi)=0\\ T\le\Im(\rho)\le2T}} |L'(\rho,\chi)|
\label{eq:goal}
\end{equation}
from below as $T\to\infty$, uniformly in the conductor aspect.

One motivation for studying \eqref{eq:goal} is that the derivative at a zero detects whether the zero is simple and is sensitive to the
spacing of nearby zeros. Indeed, a zero $\rho$ is simple if and only if $L'(\rho,\chi)\ne0$. If $\rho'$ is another zero near $\rho$, one can write
\[
L(s,\chi)=(s-\rho)(s-\rho')G(s),\qquad
L'(\rho,\chi)=(\rho-\rho')G(\rho),
\]
where $G$ is holomorphic near $\rho$. Consequently, $|L'(\rho,\chi)|$ reflects the local spacing of the zeros near $\rho$. Our lower bounds for \eqref{eq:goal} then guarantee a simple nontrivial zero in every sufficiently large dyadic interval $[T,2T]$ under the stated hypotheses. Odlyzko's numerical computations~\cite{Odlyzko} illustrate this relationship for $\zeta(s)$.

The classical large values problem concerns values of $\zeta(s)$ on a vertical line. Titchmarsh~\cite[Theorem~8.12]{Titchmarsh} showed that, for fixed $1/2\le\sigma<1$ and $\varepsilon>0$, the bound 
\[
|\zeta(\sigma+it)|\ge\exp((\log t)^{1-\sigma-\varepsilon})
\]
holds for arbitrarily large $t$. For fixed $1/2<\sigma<1$, Montgomery~\cite{Montgomery} strengthened
this result by proving a lower bound of the form
\[
\max_{T \le t\le 2T} \log|\zeta(\sigma+it)| \gg \frac{(\log T)^{1-\sigma}}{(\log\log T)^\sigma}.
\] 
On the critical line, he proved under RH that, for some $c>0$ and arbitrarily large $t$,
\begin{equation}\label{eq:lowerbound}
\left|\zeta\left(\frac12+it\right)\right|
\gg \exp\left(c\sqrt{\frac{\log t}{\log\log t}}\right).
\end{equation}
Independently of Montgomery, Balasubramanian and Ramachandra~\cite{B-R} obtained an unconditional lower bound of the same order. Soundararajan~\cite{Soundararajan} introduced the resonance method and proved that
\[
\max_{T\le t\le 2T} \left|\zeta\left(\frac12+it\right)\right| \ge \exp\left((1+o(1)) \sqrt{\frac{\log T}{\log\log T}}\right).
\] 
The method turns the search for large values into the problem of choosing a Dirichlet polynomial whose weights amplify those values in a mean-value calculation. Bondarenko and Seip~\cite{B-S-GCD,BS-extreme} refined the method to gain a factor of $\sqrt{\log\log\log T}$ in the exponent for maxima over $[T^\beta,T]$, with $0<\beta<1$ fixed.

Beyond the Riemann zeta function, Aistleitner and Pa\'nkowski~\cite{A-P} used resonance to obtain large values on vertical lines for certain members of the Selberg class. Li~\cite{Junxian} used resonance to study large values of $L(\rho,\chi)$ as $\rho$ ranges over the zeros of a different $L$-function from a class that includes certain members of the Selberg class.

For derivatives evaluated at zeros of the same $L$-function, the Riemann zeta function provides a natural precedent. Under RH, Gonek~\cite{Gonek-Mean} obtained an asymptotic formula for the discrete second moment of $\zeta'(\rho)$, and Ng~\cite{Ng-4th} established the order of magnitude of its discrete fourth moment. Ng~\cite{Ng-discrete,Ng-Extreme} also obtained extreme-value bounds. Under RH alone, he showed that $|\zeta'(\rho)|\gg_A(\log\gamma)^A$ for every fixed $A>0$ and arbitrarily large ordinates $\gamma$. Under the additional assumption of a strong zero-free-region hypothesis for Dirichlet $L$-functions, he strengthened this to
\[
|\zeta'(\rho)|\gg \exp\left(c\sqrt{\frac{\log\gamma}{\log\log\gamma}}\right)
\]
for some $c>0$ and arbitrarily large ordinates $\gamma=\Im(\rho)$ of nontrivial zeros of $\zeta(s)$.

For a fixed primitive Dirichlet character $\chi$, the analog of the Farmer--Gonek--Hughes conjecture~\cite{Farmer-Gonek-Hughes} predicts that the logarithm of the maximum of $|L(\tfrac12+it,\chi)|$ over $T\le t\le 2T$ has leading term $\sqrt{\tfrac12\log T\,\log\log T}$. This scale also provides a heuristic benchmark for the continuous maximum of $|L'(\tfrac12+it,\chi)|$. For the discrete maximum at zeros, combining the random-matrix right-tail estimate of Hughes, Keating, and O'Connell~\cite{Hughes-Keating-OConnell} with a Farmer--Gonek--Hughes-type model for the maximum suggests that
\[
\log\max_{\substack{L(\rho,\chi)=0\\T\le\Im(\rho)\le 2T}} |L'(\rho,\chi)| = \left(\frac1{\sqrt2}+o(1)\right)\sqrt{\log T\,\log\log T}.
\]

The first-moment formula of Kaptan, Karabulut, and Y{\i}ld{\i}r{\i}m~\cite{KKY} gives an unconditional lower bound of order $\log T$ for this discrete maximum, uniformly for primitive characters of conductor $q\le(\log T)^A$ with $A>0$ fixed. Under RH for $L(s,\chi)$, Chandee's Littlewood-type bound~\cite[Corollary~1.1]{Chandee}, together with the functional equation and Cauchy's formula, gives the pointwise upper bound
\[
|L'(\rho,\chi)|\ll
\exp\left(c\frac{\log\bigl(q(|\gamma|+3)\bigr)}
{\log\log\bigl(q(|\gamma|+3)\bigr)}\right),
\qquad \gamma=\Im(\rho),\quad |\gamma|\ge3,
\]
with absolute constants.

Assuming RH for $L(s,\chi)$, we now state our main results concerning conductor-uniform lower bounds for the maximum of $|L'(\rho,\chi)|$ over its nontrivial zeros in dyadic intervals. We obtain these bounds by combining a character-twisted resonator with the classical zero-free region and Siegel's theorem.

\begin{thm}
\label{thm:unif-ZFR}
Fix $A>0$. There exist constants $c=c(A)>0$ and $T_0=T_0(A)$ such that for $T\ge T_0$ and  primitive Dirichlet character $\chi$ of conductor $1\le q\le(\log T)^A$, if the Riemann hypothesis holds for $L(s,\chi)$, then
\[
\max_{\substack{L(\rho,\chi)=0\\ T\le\Im(\rho)\le 2T}}
|L'(\rho,\chi)|
\gg_A \exp \left(c\left(\frac{\log T}{(\log\log T)^2}\right)^{1/4}
\right).
\]
The implied constant and $T_0$ are uniform in $q$ and $\chi$. The threshold $T_0$ is ineffective due to the use of Siegel's theorem.
\end{thm}

\begin{cor}\label{cor:fixed-ZFR}
For any fixed primitive Dirichlet character $\chi$, assuming the Riemann hypothesis for $L(s,\chi)$, the lower bound in Theorem~\ref{thm:unif-ZFR} holds for all sufficiently large $T$.
\end{cor}

Under a fixed zero-free half-plane $\Re(s)>1-\delta$ for all primitive Dirichlet $L$-functions, the same character-twisted resonator method yields the following stronger lower bound.

\begin{thm}
\label{thm:unif-QRH}
Fix $0<\delta\le 1/2$, and assume that every primitive Dirichlet $L$-function is zero-free in $\Re(s)>1-\delta$. There exist constants $c=c(\delta)>0$ and $T_0=T_0(\delta)$ such that, for every $T\ge T_0$ and every primitive Dirichlet character $\chi$ of conductor $1\le q\le T^{\delta/2}$ for which the Riemann hypothesis holds for $L(s,\chi)$, we have
\[
\max_{\substack{L(\rho,\chi)=0\\ T\le\Im(\rho)\le2T}} |L'(\rho,\chi)| \gg_\delta \exp\left(c\sqrt{\frac{\log T}{\log\log T}}\right).
\]
The implied constant and the threshold $T_0$ are uniform in $q$ and $\chi$.
\end{thm}

\begin{cor}
\label{cor:fixed-QRH}
For any fixed primitive Dirichlet character $\chi$, assuming the Riemann hypothesis for $L(s,\chi)$ and the zero-free-region hypothesis of Theorem~\ref{thm:unif-QRH}, the lower bound in that theorem holds for all sufficiently large $T$.
\end{cor}

The conductor range in each theorem is determined by the estimates for the auxiliary character sums. In the classical case, Siegel's theorem lets us exclude the exceptional character uniformly for $q\le(\log T)^A$, with an ineffective threshold. A fixed zero-free half-plane gives a power saving in these sums, allowing a longer resonator and extending uniformity to $q\le T^{\delta/2}$.

\begin{rek}
Recent claimed results on fixed zero-free half-planes for Dirichlet $L$-functions \cite{OpenAI-1112,OpenAI-78}, if fully established, would supply the zero-free region hypothesis of Theorem~\ref{thm:unif-QRH}, leaving only RH for the individual $L(s,\chi)$ as an assumption. Moreover, recent claimed proofs of the Generalized Riemann Hypothesis for Dirichlet $L$-functions by Alp\"oge and of the Extended Riemann Hypothesis for Dedekind zeta functions by OpenAI have been accompanied by Lean formalizations that have passed independent verification checks \cite{AlpogeRH,OpenAI-ERH,Rubinstein,Sutherland-ERH}. Either of the latter results, once fully established as stated, would supply both hypotheses of Theorem~\ref{thm:unif-QRH} with $\delta=1/2$, thereby making the corresponding conductor-uniform lower bound unconditional.
\end{rek}

\begin{rek}
We expect that analogous lower bounds hold for
\[
\max_{\substack{L(\rho,\chi)=0\\ T\leq\Im(\rho)\leq2T}} |L^{(k)}(\rho,\chi)|
\]
for every fixed $k\geq2$, with the same exponential scales and conductor uniformity, and with an additional factor of $(\log T)^{k-1}$ in the lower bounds. We are currently investigating this problem through a shifted weighted-moment calculation, which may also allow us to establish lower bounds uniformly for a range of $k$ growing with $T$.
\end{rek}

\subsection*{Asymptotic notation}

We write $f=O(g)$ or $f\ll g$ if $|f|\le C|g|$ for some $C>0$, $f\gg g$ if $g\ll f$, and $f\asymp g$ if both $f\ll g$ and $g\ll f$. We write $f=o(g)$ as $T\to\infty$ if $f/g\to0$. Subscripts indicate the dependence of implied constants, which are otherwise independent of $q$ and $\chi$ in the stated ranges. Unless otherwise specified, $c$ denotes a positive constant that may vary from occurrence to occurrence, with its dependence on relevant parameters indicated where necessary.

\subsection*{Acknowledgments} 
This work was initiated at the WIN7 workshop held at the Banff International Research Station, and the authors thank the organizers of the workshop and BIRS for providing an opportunity for collaboration. ChatGPT was used to cross-check selected algebraic computations and to help revise portions of the exposition, and the authors take responsibility for the final manuscript. AM is partially supported by Simons Foundation Grant TSM-00002309.

\section{Proof Strategy}\label{sec:proof strategy}

\subsection{Properties of Dirichlet \texorpdfstring{$L$}{L}-functions}\label{subsec:L}

We begin by recording the standard analytic properties of Dirichlet $L$-functions that will be used throughout the contour argument; see, for example, \cite{Davenport,I-K,T-theory-of-functions}.

Let $\chi$ be a primitive Dirichlet character of conductor $q\ge1$.
For $\Re(s)>1$, its Dirichlet $L$-function is given by the absolutely
convergent series and Euler product
\[
L(s,\chi)=\sum_{n=1}^{\infty}\frac{\chi(n)}{n^s}
=\prod_p\left(1-\frac{\chi(p)}{p^s}\right)^{-1}.
\]
Logarithmic differentiation gives
\[
-\frac{L'}{L}(s,\chi)
=\sum_{n=1}^{\infty}\frac{\Lambda(n)\chi(n)}{n^s},
\qquad \Re(s)>1,
\]
where $\Lambda$ denotes the von Mangoldt function. For $q>1$,
$L(s,\chi)$ extends to an entire function. For $q=1$, the unique trivial
character gives $L(s,\chi)=\zeta(s)$, the Riemann zeta function, which has a simple pole at
$s=1$ with residue $1$.

Let $a\in\{0,1\}$ be determined by $\chi(-1)=(-1)^a$. The Gauss sum
associated with $\chi$ is
\[
\tau(\chi)=\sum_{r\bmod q}\chi(r)e\left(\frac{r}{q}\right),
\qquad e(t)=e^{2\pi i t}.
\]
The functional equation takes the form
\begin{equation}\label{eq:FE}
L(s,\chi)=\Delta(s,\chi)L(1-s,\overline{\chi}),
\end{equation}
where
\[
\Delta(s,\chi)
=
W(\chi)\left(\frac{q}{\pi}\right)^{\frac12-s}
\frac{\Gamma\left(\frac{1-s+a}{2}\right)}
{\Gamma\left(\frac{s+a}{2}\right)},
\qquad
W(\chi)=\frac{\tau(\chi)}{i^a\sqrt q},
\]
and $|W(\chi)|=1$.

For $s=\sigma+it$ with $t>0$, Stirling's formula gives
\begin{equation}\label{eq:Delta-Stirling}
\Delta(s,\chi)
=
W(\chi)\left(\frac{qt}{2\pi}\right)^{\frac12-\sigma-it}
e^{it+i\pi(1-2a)/4}
\left(1+O(t^{-1})\right).
\end{equation}
This also gives the bound for $\Delta$ below, while the
corresponding expansion for $\Gamma'/\Gamma$ gives
\begin{equation}\label{eq:Delta}
\Delta(s,\chi)\ll (qt)^{\frac12-\sigma},
\qquad
\frac{\Delta'}{\Delta}(s,\chi)
=-\log\left(\frac{qt}{2\pi}\right)+O(t^{-1}).
\end{equation}
These estimates hold uniformly for $\sigma$ in any fixed bounded
interval as $t\to\infty$, with implied constants depending only
on that interval and independent of $q$ and $\chi$.

\subsection{The resonance framework}\label{subsec:resonance framework} 

We now describe the resonance mechanism underlying the proof. We use Soundararajan's resonance method~\cite{Soundararajan} in the discrete setting developed by Ng~\cite{Ng-discrete,Ng-Extreme}. Let $\rho=\beta+i\gamma$ range over the nontrivial zeros of $L(s,\chi)$, counted with multiplicity. For any heights $T_1, T_2 > 0$, we consider the weighted first moment and zeroth moment
\begin{align}
S(T_1, T_2) &:=\sum_{\substack{L(\rho,\chi)=0\\ T_1 \le \gamma\le T_2}}
L'(\rho,\chi)X(\rho)Y(1-\rho), \label{eq:S}\\
S_0(T_1,T_2)&:=\sum_{\substack{L(\rho,\chi)=0\\ T_1 \le \gamma\le T_2}}
X(\rho)Y(1-\rho), \label{eq:S_0}
\end{align}
where
\begin{equation}\label{eq:X,Y}
    X(s) :=\sum_{n\le M}\frac{x_n}{n^s},
\qquad
Y(s) :=\sum_{n\le M}\frac{y_n}{n^s}.
\end{equation}
The coefficients $x_n, y_n \in \mathbb{C}$, and $M \ge 1$ will be specified later, with their choice following from the resonance argument and the range of conductors under consideration.

Assuming the Riemann hypothesis for $L(s,\chi)$, every nontrivial zero $\rho$ satisfies $\beta=1/2$. If we choose $y_n=\overline{x_n}$, then
\[
X(\rho)Y(1-\rho)=|X(\rho)|^2.
\]
Hence, provided $S_0(T_1,T_2) >0$,
\[
\max_{\substack{L(\rho,\chi)=0\\ T_1\le\gamma\le T_2}}
|L'(\rho,\chi)|
\ge \frac{|S(T_1,T_2)|}{S_0(T_1,T_2)}.
\]
This reduces the problem to estimating the two weighted moments. The zeroth moment $S_0(T_1,T_2)$ is comparatively straightforward and can be treated by adapting \cite[Theorem~5.1]{Junxian} to the present setting, while the main work lies in the analysis of $S(T_1,T_2)$ and in the subsequent choice of resonator coefficients.

\subsection{Frequently used notation}\label{subsec:proof-notation}

For convenience, we collect here the notation used frequently throughout the rest of the paper.

\begin{itemize}
    \item $\chi$ denotes a primitive Dirichlet character of conductor $q\ge 1$.
    \item $T \ge 2$ is sufficiently large.
     \item $1 \le M \le T$. 
    \item $\mathcal L = \log(qT)$.
    \item $\kappa=1+\mathcal L^{-1}$.
    \item $L_v=\log(qT/(\pi v))$.
    \item $T < T_1 <T+1 $ and
    $2T-1 < T_2 < 2T$ are chosen such that 
    \begin{equation}\label{eq:choose T_1 T_2} 
    \min_{\rho=\beta+i\gamma}|T_j-\gamma|\gg\mathcal L^{-1}, \qquad j=1,2.
    \end{equation}
    Here, $T_1$ and $T_2$ exist by the standard zero-counting estimate.
    \item $S(T_1,T_2)$ and $S_0(T_1,T_2)$ are defined in Section~\ref{subsec:resonance framework}. We work with these moments throughout, using the above choices of $T_1$ and $T_2$.
    \item $(x_n)$ and $(y_n)$ are sequences of complex numbers supported on $n\le M$.
    \item $X(s)$ and $Y(s)$ are defined as in Section \ref{subsec:resonance framework}.  
    \item $\overline{X}(s)$ and $\overline{Y}(s)$ denote the polynomials of their conjugated coefficients:
\begin{equation}\label{eq:conjugate-X,Y}
    \overline{X}(s) :=\sum_{n\le M}\frac{\overline{x_n}}{n^s}, \qquad \overline{Y}(s) :=\sum_{n\le M}\frac{\overline{y_n}}{n^s}.
\end{equation}
    \item For a sequence $(a_n) \subseteq \mathbb{C}$ supported on $n\le M$, we write \begin{equation}\label{eq:norms}
    \lVert a_n\rVert_1=\sum_{n\le M}|a_n|, \qquad \lVert a_n\rVert_\infty=\max_{n\le M}|a_n|.
    \end{equation}
    \item $e(t) = e^{2\pi it}$.
    \item $\log_2 x=\log\log x$. 
    \item $\log_3 x=\log\log\log x$.
    \item $*$ denotes the Dirichlet convolution.
    \item $\mu$ denotes the M\"obius function.
    \item $\phi$ for Euler's totient function.
    \item $\tau_r$ for the $r$-fold divisor function. In particular, $\tau(n)=\tau_2(n)$.
    \item $\Lambda(n)$ denotes the von Mangoldt function.
    \item $\Lambda_\chi(n)=\Lambda(n)\chi(n)$ and $ \Lambda_{\overline{\chi}}(n)=\Lambda(n)\overline{\chi(n)}$.
    \item $(\chi\log)(n)=\chi(n)\log n.$
    \item $p^v\parallel n$ means $v$ is the exact exponent of $p$ in $n$.
    \item $j(n)=\prod_{p\mid n}(1+10p^{-1/2})$
    \item $\tau(\chi)$ is the Gauss sum of $\chi$.
    \item $\gamma_E$ denotes Euler's constant.
    \item $\gamma_1$ denotes the first Stieltjes constant.
\end{itemize}

\subsection{The weighted zeroth moment
\texorpdfstring{$S_0(T_1,T_2)$}{S0}}

We begin with $S_0(T_1,T_2)$. Specializing \cite[Theorem~5.1]{Junxian} to Dirichlet $L$-functions and keeping track of the conductor dependence yields the following estimate, uniform in $q$.

\begin{thm}
\label{thm:S0-uniform}

Suppose that complex sequences $(x_n)$ and $(y_n)$ are supported on $n\le M$ with $y_n=\overline{x_n}$. Then
\begin{equation}
\begin{aligned}
S_0(T_1, T_2)=&\frac{1}{2\pi}\left(\int_{T_1}^{T_2}\log\left(\frac{qt}{2\pi}\right)\,dt\right)\sum_{m\le M}\frac{x_my_m}{m}\\
&-\left(\frac{T_2-T_1}{2\pi}\right)\sum_{m\le M}\frac{(\Lambda_\chi*x)(m)y_m+(\Lambda_{\overline{\chi}}*y)(m)x_m}{m}+\mathcal E_0.
\end{aligned}
\end{equation}
Furthermore, for every $\varepsilon>0$,
\begin{equation}
\begin{aligned}
\mathcal E_0
\ll_\varepsilon{}&
\mathcal L^2 M
\left\lVert\frac{x_n}{n}\right\rVert_1
\left\lVert\frac{y_n}{n}\right\rVert_1 +\mathcal L^2 M^\varepsilon
\left(
\lVert x_n\rVert_1
\left\lVert\frac{y_n}{n}\right\rVert_1
+
\lVert y_n\rVert_1
\left\lVert\frac{x_n}{n}\right\rVert_1
\right)\\
&+\mathcal L^2 M^{1+\varepsilon}
\left(
\left\lVert\frac{x_n}{n}\right\rVert_1
\lVert y_n\rVert_\infty
+
\left\lVert\frac{y_n}{n}\right\rVert_1
\lVert x_n\rVert_\infty
\right).
\end{aligned}
\end{equation}
\end{thm}

\begin{proof}
We follow closely the proof of \cite[Theorem 5.1]{Junxian}, keeping track of the dependence on the conductor $q$. By the same choices of $T_1$ and $T_2$, we have
\[
\frac{L'}{L}(\sigma+iT_j,\chi)\ll\mathcal L^2,
\qquad -1\le\sigma\le2,\quad j=1,2,
\]
with an absolute implied constant. For $\Delta'/\Delta$, we use the uniform asymptotic as in \eqref{eq:Delta}.

Since $|\Lambda_\chi(n)|\le\Lambda(n)$, the coefficient estimates in the cited proof apply with $\theta_F=0$, uniformly in $q$. Moreover, since $M\le T$, we have
\[
M^{\kappa-1}\le e,\qquad \sum_{n\ge1}\frac{|\Lambda_\chi(n)|}{n^\kappa} \le -\frac{\zeta'}{\zeta}(\kappa)\ll\mathcal L,
\]
with an absolute implied constant. We use the same contour decomposition, with $\mathcal L$ in place of $\log T$ in the horizontal and off-diagonal estimates. This gives the stated formula and error term with an implied constant independent of $q$ and $\chi$.
\end{proof}

\subsection*{Organization of the paper}
In Section~\ref{sec:prelim-manipulations}, we decompose the weighted first moment into horizontal, right, and left contour integrals and evaluate the first two. Section~\ref{sec:main term of left integral} is devoted to the left integral, including the uniform convolution estimate that forms the main technical input. In Section~\ref{sec:resonator}, we construct the character-twisted resonator and establish the required estimates for its coefficients. Finally, Section~\ref{sec:proof-main} combines the moment asymptotics and resonator estimates to prove Theorems~\ref{thm:unif-ZFR} and~\ref{thm:unif-QRH}.

%%%%%%%%%%%%%%%%%%%%%%%%%
%%%%%%%%%%%%%%%%%%%%%%%%%
\section{Contour Analysis of  \texorpdfstring{$S(T_1, T_2)$}{S}}
\label{sec:prelim-manipulations}

Recall the notation in Section~\ref{subsec:resonance framework}. Having evaluated the zeroth moment $S_0(T_1, T_2)$, we now turn to the weighted first moment $S(T_1, T_2)$, with the same admissible contour heights $T_1$ and $T_2$ as in \eqref{eq:choose T_1 T_2}. 

To start, we differentiate \eqref{eq:FE} and obtain
\begin{equation}\label{eq:FE2}
L'(s,\chi)=-\Delta(s,\chi)\left(L'(1-s,\overline{\chi})-\frac{\Delta'}{\Delta}(s,\chi)L(1-s,\overline{\chi})\right).
\end{equation}
Since $L(1-\rho,\overline{\chi})=0$ whenever $L(\rho,\chi)=0$, it follows that
\[
L'(\rho,\chi)=-\Delta(\rho,\chi)L'(1-\rho,\overline{\chi}).
\]

Recall that $\kappa=1+\mathcal{L}^{-1}$ with $\mathcal{L}=\log(qT)$. Let $\mathcal C$ be the positively oriented rectangle with vertices $\kappa+iT_1$, $\kappa+iT_2$, $1-\kappa+iT_2$, and $1-\kappa+iT_1$. Since $T_1,T_2\asymp T$ with $T$ sufficiently large, the trivial zeros of $L(1-s,\overline{\chi})$ are outside $\mathcal C$. By the definition of $S(T_1, T_2)$ in \eqref{eq:S} and the residue theorem, it follows that
\begin{equation}\label{eq:integral-S}
\begin{aligned}
S(T_1, T_2) &=-\sum_{T_1\le \gamma \le T_2}\Delta(\rho,\chi)L'(1-\rho,\overline{\chi})X(\rho)Y(1-\rho)\\
&=\frac{1}{2\pi i}\int_{\mathcal C}\frac{L'}{L}(1-s,\overline{\chi})\Delta(s,\chi)L'(1-s,\overline{\chi})X(s)Y(1-s)\,ds\\
&=:S_R-S_L+S_H,
\end{aligned}
\end{equation}
where
\begin{align}
S_R&=\frac{1}{2\pi i}\int_{\kappa+iT_1}^{\kappa+iT_2}\frac{L'}{L}(1-s,\overline{\chi})\Delta(s,\chi)L'(1-s,\overline{\chi})X(s)Y(1-s)\,ds,
\label{def:S_R}\\
S_L&=\frac{1}{2\pi i}\int_{1-\kappa+iT_1}^{1-\kappa+iT_2}\frac{L'}{L}(1-s,\overline{\chi})\Delta(s,\chi)L'(1-s,\overline{\chi})X(s)Y(1-s)\,ds,
\label{def:S_L}\\
S_H&=\frac{1}{2\pi i}\int_{1-\kappa+iT_1}^{\kappa+iT_1}\frac{L'}{L}(1-s,\overline{\chi})\Delta(s,\chi)L'(1-s,\overline{\chi})X(s)Y(1-s)\,ds\label{def:S_H}\\
&\quad-\frac{1}{2\pi i}\int_{1-\kappa+iT_2}^{\kappa+iT_2}\frac{L'}{L}(1-s,\overline{\chi})\Delta(s,\chi)L'(1-s,\overline{\chi})X(s)Y(1-s)\,ds.\notag
\end{align}

\subsection{Horizontal integrals \texorpdfstring{$S_H$}{SH}}

We first estimate the contribution from the horizontal sides of the contour, that is, $S_H$ as defined in \eqref{def:S_H}. Our goal is to show that this contribution is sufficiently small compared with the main terms arising from the two vertical integrals. 

On the upper and lower horizontal edges, we write $s=\sigma+iT_j$, where
\[
1-\kappa\le \sigma\le \kappa, \qquad j=1,2.
\]
Let $1 \le M \le T$. For $s$ in the above range, we have the following uniform estimates:
\begin{itemize}
    \item $\Delta(s,\chi)\ll(qT)^{\frac12-\sigma}$.
    \item $L'(1-s,\overline{\chi})\ll_\varepsilon(qT)^{\sigma/2+\varepsilon}$, by the convexity bound and Cauchy's formula.
    \item $X(s)\ll M^{\max\{1-\sigma,0\}}\left\lVert\frac{x_n}{n}\right\rVert_1$.
    \item $Y(1-s)\ll M^{\max\{\sigma,0\}}\left\lVert\frac{y_n}{n}\right\rVert_1$.
    \item $\frac{L'}{L}(1-s,\overline{\chi})\ll\mathcal L^2$, by our choice of $T_1$ and $T_2$.
\end{itemize}
All implied constants are independent of $q$ and $\chi$. Here the norms are taken over $n \le M$ as defined in \eqref{eq:norms}. Recall the definitions of $X(s)$ and $Y(s)$ in \eqref{eq:X,Y}. Since $1-\kappa\le\sigma\le\kappa$, we have $\max\{1-\sigma,0\}+\max\{\sigma,0\}\le\kappa,$ and hence
\[
X(s)Y(1-s) \ll M^\kappa \left\lVert\frac{x_n}{n}\right\rVert_1 \left\lVert\frac{y_n}{n}\right\rVert_1.
\]
Since $1 \le M\le T$, we obtain
\[
M^\kappa = M\exp\left(\frac{\log M}{\log(qT)}\right) \ll M.
\]
Moreover,
\[
\Delta(s,\chi)L'(1-s,\overline{\chi}) \ll_\varepsilon (qT)^{\frac12-\frac{\sigma}{2}+\varepsilon}.
\]
Since $\sigma\ge1-\kappa=-\mathcal L^{-1}$, it follows that $(qT)^{-\sigma/2}\ll 1$,
and therefore
\[
\Delta(s,\chi)L'(1-s,\overline{\chi}) \ll_\varepsilon(qT)^{\frac12+\varepsilon}.
\]
Combining these estimates and absorbing the factor $\mathcal L^2$ into $(qT)^\varepsilon$, we obtain
\begin{equation}\label{eq:estimate of S_H}
   S_H \ll_\varepsilon M(qT)^{\frac12+\varepsilon} \left\lVert\frac{x_n}{n}\right\rVert_1 \left\lVert\frac{y_n}{n}\right\rVert_1.
\end{equation}
%uniformly in $q$ and $\chi$.

\subsection{Reduction of the vertical integrals}

 Logarithmically differentiating \eqref{eq:FE}, we obtain
\begin{equation}\label{eq:FE3}
    \frac{L'}{L}(1-s, \overline{\chi}) = \frac{\Delta'}{\Delta}(s,\chi)-\frac{L'}{L}(s,\chi),
\end{equation}
and by \eqref{eq:FE2} and the facts that $\Delta(s,\chi) = \Delta(1-s, \overline{\chi})^{-1}$ and $\frac{\Delta'}{\Delta}(s,\chi) = \frac{\Delta'}{\Delta}(1-s, \overline{\chi})$, we have
 \begin{equation}\label{eq:FE4}
    \Delta(s, \chi) L'(1-s,\overline{\chi}) = - L'(s, \chi)+\frac{\Delta'}{\Delta}(s,\chi) L(s, \chi).
\end{equation}
By \eqref{eq:FE3} and \eqref{eq:FE4}, it follows from  \eqref{def:S_R} that
\begin{equation}\label{eq:S_R}
     S_R = \frac{1}{2\pi i} \int_{\kappa+iT_1}^{\kappa+iT_2} \Big(\Big(\frac{\Delta'}{\Delta}\Big)^2(s,\chi) L(s, \chi) - 2 \frac{\Delta'}{\Delta}(s,\chi)L'(s, \chi) + \frac{L'}{L}(s,\chi) {L'}(s,\chi)\Big)X(s)Y(1-s)\,ds.
\end{equation}

For the left integral $S_L$ as defined in \eqref{def:S_L}, we write
\begin{equation}
\begin{aligned}
    S_L &= \frac{1}{2\pi i} \int_{1-\kappa+iT_1}^{1-\kappa+iT_2} \frac{L'}{L}(1-s, \overline{\chi}) \Delta(s,\chi) L'(1-s, \overline{\chi})X(s)Y(1-s)\,ds\\
    &= \frac{1}{2\pi} \int_{T_1}^{T_2}  \frac{L'}{L}(\kappa-it, \overline{\chi}) \Delta(1-\kappa+it,\chi) L'(\kappa-it, \overline{\chi})X(1-\kappa+it)Y(\kappa-it)\,dt\\
    &= \overline{\frac{1}{2\pi} \int_{T_1}^{T_2}  \frac{L'}{L}(\kappa+it, \chi) \Delta(1-\kappa-it,\overline{\chi}) L'(\kappa+it, \chi)\overline{X}(1-\kappa-it)\overline{Y}(\kappa+it)\,dt}\\
    &= \overline{I}_L, \label{eq:SL-IL}
\end{aligned}
\end{equation}
where
\[
I_L = \frac{1}{2\pi i} \int_{\kappa+iT_1}^{\kappa+iT_2} \Delta(1-s,\overline{\chi}) \frac{L'}{L}(s, \chi) L'(s, \chi)\overline{X}(1-s)\overline{Y}(s)\,ds.
\]
Using the estimate of $S_H$ in \eqref{eq:estimate of S_H}, we obtain 
\begin{equation}
    S = S_R-\overline{I}_L
    +O_\varepsilon\left(
    M(qT)^{\frac{1}{2}+\varepsilon}
    \left\lVert\frac{x_n}{n}\right\rVert_1
    \left\lVert\frac{y_n}{n}\right\rVert_1
    \right).
\end{equation}

\subsection{Right Integral \texorpdfstring{$S_R$}{SR}}

We next evaluate the right vertical integral $S_R$. We first record a conductor-uniform specialization of \cite[Lemma~6.2]{Junxian}, which will then be applied to the three Dirichlet series appearing in \eqref{eq:S_R}.

\begin{lem}
\label{lem:6.2-analogue} 
For some complex sequence $(\alpha_n)$, define $D(s) := \sum_{n=1}^{\infty} \alpha_n n^{-s}$. Suppose that there exists $\alpha > 0$ such that $\sum_{n=1}^{\infty} |\alpha_n| n^{-\sigma} \ll (\sigma - 1)^{-\alpha}$ as $\sigma \to 1^+$, and there exists $\theta_D\ge0$ such that $|\alpha_n| \ll_\varepsilon n^{\theta_D + \varepsilon}$. Assume that the implied constants in these hypotheses are independent of $q$ and $\chi$. 
For each integer $k\ge 0$, there exists a monic polynomial $P_k$ of degree $k$ such that%, whenever $1\le M\le T$,
\begin{align}
J_k(T) &:= \frac{1}{2\pi i} \int_{\kappa + iT_1}^{\kappa + iT_2} \left( \frac{\Delta'(s, \chi)}{\Delta(s, \chi)} \right)^k D(s) X(s) Y(1-s) \,\mathrm{d}s \notag\\
&= \frac{(-1)^k T}{2\pi}P_k\left(\log\left(\frac{qT}{2\pi} \right) \right) \sum_{nu \le M} \frac{\alpha_n x_u y_{nu}}{nu}\\
&\quad + O_{k,\alpha,\varepsilon}\bigg(\mathcal L^{k+\alpha+1}\Big(T^{\theta_D + \varepsilon} \lVert x_n\rVert_{\infty} \left\lVert\frac{y_n}{n} \right\rVert_1 + T^{\varepsilon} \left\lVert \frac{x_n}{n} \right\rVert_1 \big(\lVert y_n \rVert_{\infty} M + \lVert y_n \rVert_1\big)\Big)\bigg).
\end{align}
\end{lem}

\begin{proof}
We follow the proof of \cite[Lemma~6.2]{Junxian}, keeping track of the dependence on the conductor $q$. Recall that
\[
\frac{\Delta'}{\Delta}(s,\chi)
=
-\log\left(\frac{qt}{2\pi}\right)+O(t^{-1}),
\]
uniformly for $s$ in the range under consideration, with an implied constant independent of $q$ and $\chi$. Moreover, since $\kappa-1=\mathcal L^{-1}$, the hypothesis on the coefficients $\alpha_n$ gives
\[
\sum_{n=1}^{\infty}\frac{|\alpha_n|}{n^\kappa}
\ll (\kappa-1)^{-\alpha}
=\mathcal L^\alpha.
\]

Following the argument of \cite[Lemma~6.2]{Junxian}, we separate the diagonal contribution from the endpoint and off-diagonal terms. The error from the remainder in Stirling's formula is
\[
O_k\left(
\mathcal L^{k+\alpha}
\left\lVert\frac{x_n}{n}\right\rVert_1
\lVert y_n\rVert_1
\right),
\]
while the diagonal endpoint contribution is
\[
O_{k,\varepsilon}\left(
\mathcal L^k T^{\theta_D+\varepsilon}
\lVert x_n\rVert_\infty
\left\lVert\frac{y_n}{n}\right\rVert_1
\right).
\]
The remaining off-diagonal terms contribute
\[
O_{k,\alpha}\left(
\mathcal L^{k+\alpha}
\left\lVert\frac{x_n}{n}\right\rVert_1
\left(
\lVert y_n\rVert_1
+
M\log(2M)\lVert y_n\rVert_\infty
\right)
\right).
\]
Since $M\le T$ and $\log(2M)\ll\mathcal L$, these three estimates are absorbed by
\[
O_{k,\alpha,\varepsilon}\left(
\mathcal L^{k+\alpha+1}
\left(
T^{\theta_D+\varepsilon}
\lVert x_n\rVert_\infty
\left\lVert\frac{y_n}{n}\right\rVert_1
+
T^\varepsilon
\left\lVert\frac{x_n}{n}\right\rVert_1
\left(
M\lVert y_n\rVert_\infty+\lVert y_n\rVert_1
\right)
\right)
\right).
\]
The diagonal term is evaluated exactly as in \cite[Lemma~6.2]{Junxian}, yielding
\[
\frac{(-1)^kT}{2\pi}
P_k\left(\log\left(\frac{qT}{2\pi}\right)\right)
\sum_{nu\le M}\frac{\alpha_nx_uy_{nu}}{nu}.
\]
Combining the diagonal contribution with the preceding error estimates gives the stated formula. 
\end{proof}

\begin{lem}
\label{lem:right-integral}
For every $\varepsilon>0$, the right vertical integral $S_R$ in
\eqref{def:S_R} satisfies
\begin{align}
S_R &= \frac{T}{2\pi}\sum_{nu\le M} \frac{\chi(n)x_u y_{nu}}{nu} \left( P_2\left(\log\left(\frac{qT}{2\pi}\right)\right) + \sum_{mk=n}\Lambda(m)\log k\right) \notag\\
&\quad -\frac{T}{2\pi} \sum_{nu\le M} \frac{2\chi(n)\log n\,x_u y_{nu}}{nu} P_1\left(\log\left(\frac{qT}{2\pi}\right)\right) \notag\\
&\quad +O_\varepsilon\left(\mathcal L^4T^\varepsilon \left[\lVert x_n\rVert_\infty\left\lVert\frac{y_n}{n}\right\rVert_1+\left\lVert\frac{x_n}{n}\right\rVert_1\left(M\lVert y_n\rVert_\infty+\lVert y_n\rVert_1\right)\right]\right),
\end{align}
where $P_1$ and $P_2$ are the polynomials arising from Lemma \ref{lem:6.2-analogue}.  
\end{lem}

\begin{proof}
We apply Lemma~\ref{lem:6.2-analogue} to each of the three terms on the right-hand side of \eqref{eq:S_R}.

For the first term, take $k=2$, $\alpha=1$, and $\alpha_n=\chi(n)$. For the second term, take $k=1$, $\alpha=2$, and $\alpha_n=2\chi(n)\log n$, and use
\[
-2L'(s,\chi) = 2\sum_{n=1}^{\infty}\frac{\chi(n)\log n}{n^s}.
\]
Finally, for the third term, take $k=0$, $\alpha=3$, and $\alpha_n=(\Lambda\chi*\chi\log)(n)$, since
\[
\frac{L'}{L}(s,\chi)L'(s,\chi) = \sum_{n=1}^{\infty} \frac{(\Lambda\chi*\chi\log)(n)}{n^s}.
\]
By complete multiplicativity of $\chi$,
\[
(\Lambda\chi*\chi\log)(n) = \chi(n)\sum_{mk=n}\Lambda(m)\log k.
\]

In each case we may take $\theta_D=0$. Indeed, $|\chi(n)|\le1$, $|\chi(n)\log n|\ll_\varepsilon n^\varepsilon$, and
\[
|(\Lambda\chi*\chi\log)(n)| \le \sum_{mk=n}\Lambda(m)\log k \le (\log n)^2 \ll_\varepsilon n^\varepsilon.
\]
Moreover, as $\sigma\to1^+$,
\[
\sum_{n=1}^{\infty}\frac{|\chi(n)|}{n^\sigma} \ll(\sigma-1)^{-1}, \quad  \sum_{n=1}^{\infty}\frac{|\chi(n)|\log n}{n^\sigma} \ll(\sigma-1)^{-2}, \quad 
\sum_{n=1}^{\infty} \frac{|(\Lambda\chi*\chi\log)(n)|}{n^\sigma} \ll(\sigma-1)^{-3},
\]
with implied constants independent of $q$ and $\chi$. Thus the hypotheses of the preceding lemma are satisfied with $(k,\alpha)=(2,1)$, $(1,2)$, and $(0,3)$, respectively. In each case, $k+\alpha+1=4$. Substituting the corresponding main terms and combining the three error terms gives the stated formula.
\end{proof}

\subsection{Left Integral \texorpdfstring{$S_L$}{SL}}

We now evaluate the left integral. Our aim in this section is to prove the following result, which is the analog of \cite[Theorem~6.4]{Junxian} in our setting.

\begin{thm}\label{thm:6.4}
With $C_0(h,qk)$, $C_1(h,qk)$, and $W_1(q)$ defined in Lemma~\ref{lem:6.8}, we let
\begin{align}
\mathcal A(u) &=\sum_{hk=u}\mu(k)\left(\log k+\log 2+C_1(h,qk)\right),\\
\mathcal B(u) &=\sum_{hk=u}\mu(k)\left(\frac12(\log k)^2+\left(\log 2+C_1(h,qk)\right)\log k+C_0(h,qk)+(\log 2)C_1(h,qk)-\frac{(\log 2)^2}{2}\right).
\end{align}
In particular, defining $\delta(u)$ to be $1$ if $u=1$ and $0$ otherwise, we have, for $(u,q)=1$,
\[
\mathcal A(u)
=
\left(\log 2-1-\gamma_E-W_1(q)\right)\delta(u)
+\Lambda(u)
+\sum_{p^r=u}\frac{\log p}{p-1},
\]
where the last sum is zero unless $u$ is a positive power of a prime. Suppose that $x_n$ and $y_n$ are multiplicative functions supported on squarefree integers coprime to $q$. Then $I_L$ defined in \eqref{eq:SL-IL} satisfies 
\begin{align}
I_L
&=
\frac{T}{2\pi}
\sum_{su\le M}\frac{\overline{x}_{su}\chi(u)}{su}
\sum_{\substack{sv\le M\\(v,uq)=1}}
\frac{\overline{y}_{sv}\overline{\chi}(v)}{v}
\left(\frac12\delta(u)L_v^2+\mathcal A(u)L_v+\mathcal B(u)\right)
+\mathcal E+\mathcal E_{\overline{\chi}}
\notag\\
&\quad
+O\left(
q^{1/2}T^{1/2}\mathcal L^3
\left\lVert\frac{y_n}{n}\right\rVert_1
\lVert x_n\rVert_1
+
q^{1/2}T^{1/2}\log^4(qMT)\mathcal L
\lVert y_n\rVert_\infty
\lVert x_n\rVert_1
\right).
\label{eq:theorem-6.4-main}
\end{align} 
Furthermore, the error terms $\mathcal E$ and $\mathcal E_{\overline{\chi}}$ satisfy the following estimates.

{\rm \noindent\textbf{Case I: Classical zero-free region.}} Fix $A>0$ and suppose that
\[
1\le q\le(\log T)^A, \qquad M\le\exp\left(a\sqrt{\log T}\right),
\]
where $a=a(A)>0$ is sufficiently small. Let $B=B(q,R_0)$ be chosen as in Lemma~\ref{lem:6.8} with cutoff $R_0=\exp(2\sqrt{\log T})$. If $B>1$, assume that $x_n=y_n=0$ whenever $B\mid n$.

Then there exists $c =c(A)>0$ such that, for every
$\varepsilon>0$ and all sufficiently large $T$,
\[
\mathcal E
\ll_{A,\varepsilon}
q^{1+\varepsilon}T e^{-c\sqrt{\log T}}
\lVert x_n\rVert_1
\lVert y_n\rVert_\infty
\left\lVert\frac{y_n}{n}\right\rVert_1,
\]
and
\[
\mathcal E_{\overline{\chi}}
\ll_{A,\varepsilon}
\frac{q^{1+\varepsilon}}{\phi(q)}
T e^{-c\sqrt{\log T}}
\left\lVert\frac{x_n}{n}\right\rVert_1
\lVert y_n\rVert_\infty
\left\lVert\frac{y_n}{n}\right\rVert_1.
\]
The constant $c$ and the implied constants are effective and uniform
in $q$, $\chi$, $T$, $M$, and the coefficients. The threshold for $T$
is uniform in $q$ and $\chi$, but ineffective by Siegel's theorem.

\smallskip
\noindent{\rm \textbf{Case II: Fixed zero-free half-plane.}}
Fix $0<\delta\le 1/2$ and assume every primitive Dirichlet
$L$-function is zero-free in $\Re(s)>1-\delta$. Fix $A>0$ and $0<\varepsilon<\delta$, and suppose that
\[
qM^2 \le\frac{T}{2\pi},
\qquad
q\le\left(\frac{T}{2\pi M}\right)^A.
\]
Then 
\[
\mathcal E
\ll_{A,\delta,\varepsilon}
q^{1+\varepsilon}T^{1-\delta+\varepsilon}M^{1/2+\delta+\varepsilon}
\lVert x_n\rVert_1
\lVert y_n\rVert_\infty
\left\lVert\frac{y_n}{n}\right\rVert_1,
\]
and
\[
\mathcal E_{\overline{\chi}}
\ll_{A,\delta,\varepsilon}
\frac{(qT)^{1-\delta+\varepsilon}}{\phi(q)}
M^{\delta+\varepsilon}
\left\lVert\frac{x_n}{n}\right\rVert_1
\lVert y_n\rVert_\infty
\left\lVert\frac{y_n}{n}\right\rVert_1.
\]
\end{thm}

To prove Theorem \ref{thm:6.4}, we begin with some initial reduction of $I_L$ into an exponential sum. Recall the definition of $\overline{Y}(s)$ in \eqref{eq:conjugate-X,Y}, with the convention that $y_w=0$ for $w>M$. We write
\begin{equation}
     \frac{L'}{L}(s, \chi) L'(s, \chi)\overline{Y}(s) = \sum_{m=1}^{\infty} a(m)m^{-s},
\end{equation}
where
\begin{equation}
    a(m)= \sum_{uvw=m} \Lambda(u) \chi(u) \log(v) \chi(v) \overline{y_w}.
\end{equation}
Thus, it follows that
\begin{equation}
    \begin{aligned}
        I_L &= \frac{1}{2\pi i} \int_{\kappa+iT_1}^{\kappa+iT_2} \Delta(1-s,\overline{\chi}) \sum_{m=1}^{\infty} a(m)m^{-s} \sum_{k\le M}\frac{\overline{x_k}}{k^{1-s}}\,ds.
    \end{aligned}
\end{equation}
Since $\kappa = 1+ \mathcal{L}^{-1} >1$, the Dirichlet series involved are absolutely convergent on the line of integration, and hence we may interchange the sums and the integral. Therefore,
\[
I_L
=\frac{1}{2\pi i}\sum_{k\le M}\frac{\overline{x_k}}{k}
\sum_{m=1}^{\infty}a(m)
\int_{\kappa+iT_1}^{\kappa+iT_2}
\Delta(1-s,\overline{\chi})
\left(\frac{m}{k}\right)^{-s}\,ds.
\]

To estimate the integral above, we use the following specialization of Lemma~6.7 of \cite{Junxian}.

\begin{lem}
\label{lem:6.7-Junxian}
Let $\kappa_0, r > 0$. Suppose that $\delta_q(r)=1$ if
\[
\frac{T_1}{2\pi}<\frac rq\le\frac{T_2}{2\pi},
\]
and $\delta_q(r)=0$ otherwise. Then, uniformly for $\kappa_0 \le \kappa \le 2$ and $r > 0$, we have
\[
\frac{1}{2\pi i} \int_{\kappa+iT_1}^{\kappa+iT_2}\Delta(1-s,\overline{\chi})r^{-s}\,ds = \frac{\tau(\overline{\chi})}{q}\delta_q(r)e\left(-\frac rq\right)
+
O\left(q^{\kappa-\frac12}r^{-\kappa}E(r,\kappa,T)\right),
\]
where
\[
E(r,\kappa,T)\ll T^{\kappa-\frac12}+\frac{T^{\kappa+\frac12}}{\left|T-2\pi r/{q}\right|+T^{1/2}}+\frac{T^{\kappa+\frac12}}{\left|T-\pi r/{q}\right|+T^{1/2}}.
\]
\end{lem}

Applying Lemma~\ref{lem:6.7-Junxian} with $r=m/k$, we obtain
\[
\frac{1}{2\pi i} \int_{\kappa+iT_1}^{\kappa+iT_2} \Delta(1-s,\overline{\chi}) \left(\frac{m}{k}\right)^{-s}\,ds = \frac{\tau(\overline{\chi})}{q} \delta_q\left(\frac{m}{k}\right) e\left(-\frac{m}{qk}\right) + O\left(q^{\kappa-\frac12}\left(\frac{m}{k}\right)^{-\kappa}E\left(\frac{m}{k},\kappa,T\right)\right).
\]

The factor $\delta_q(m/k)$ determines the range of $m$ in the main term. Indeed, by its definition, $\delta_q(m/k)=1$ precisely
when $T_1<2\pi m/(qk)\le T_2$, or equivalently when
\[
\frac{kqT_1}{2\pi}<m\le\frac{kqT_2}{2\pi},
\]
and it vanishes otherwise. Since $T < T_1 < T+1$ and $2T-1 < T_2 < 2T$, we replace this range by $kqT/(2\pi)<m\le kqT/\pi$. The two ranges differ only on a union $J_k$ of endpoint intervals of total length $O(kq)$, on which $m\asymp kqT$. Since $|\tau(\overline{\chi})|=\sqrt q$, the resulting endpoint contribution is bounded by
\[
\mathcal E_0 = q^{-1/2} \sum_{k\le M}\frac{|x_k|}{k} \sum_{m\in J_k}|a(m)|.
\]

Substituting the preceding estimate into the expression for $I_L$, and using
\[
q^{\kappa-\frac12}\frac1k\left(\frac{m}{k}\right)^{-\kappa} = q^{\kappa-\frac12}k^{\kappa-1}m^{-\kappa} \ll q^{1/2}m^{-\kappa},
\]
together with $T^{\kappa-\frac12}\ll T^{1/2}$ and $T^{\kappa+\frac12}\ll T^{3/2}$, we obtain
\begin{equation}\label{eq: IL-split-up}
    I_L=\mathcal M+O(\mathcal E_0+\mathcal E_1+\mathcal E_2+\mathcal E_3),
\end{equation}
where
\[
\mathcal M = \frac{\tau(\overline{\chi})}{q} \sum_{k\le M}\frac{\overline{x_k}}{k} \sum_{\frac{kqT}{2\pi}<m\le\frac{kqT}{\pi}} a(m)e\left(-\frac{m}{qk}\right),
\]
and
\[
\mathcal{E}_1 = q^{1/2}T^{1/2} \sum_{k\le M}|x_k| \sum_{m=1}^{\infty}\frac{|a(m)|}{m^\kappa},
\]
\[
\mathcal{E}_2 = q^{1/2}T^{3/2}
\sum_{k\le M}|x_k| \sum_{m=1}^{\infty}\frac{|a(m)|}{m^\kappa} \left(\left|T-\frac{2\pi m}{qk}\right|+T^{1/2}\right)^{-1},
\]
and
\[
\mathcal{E}_3 = q^{1/2}T^{3/2}\sum_{k\le M}|x_k|\sum_{m=1}^{\infty}\frac{|a(m)|}{m^\kappa}\left(\left|T-\frac{\pi m}{qk}\right|+T^{1/2}\right)^{-1}.
\]
Here $\mathcal{E}_0$ denotes the endpoint error defined above.

To estimate the error terms $\mathcal{E}_1, \mathcal{E}_2$, and $\mathcal{E}_3$ above, we recall the following short-interval divisor estimate of Ng~\cite[Lemma~6.3]{Ng-discrete}.

\begin{lem}\label{lem:6.3-Ng}
Fix $\beta>0$. For sufficiently large $t$ and $t^\beta<u\le t$, we have
\[
\sum_{t<n\le t+u}\tau_3(n) \ll_\beta u(\log t)^2.
\]
\end{lem}

The preceding lemma yields the following analog of \cite[Lemma~6.5]{Junxian}.
\begin{lem}\label{lem:6.5} The integral $I_L$ defined in \eqref{eq:SL-IL} satisfies 
%Let $T\ge 2$ be sufficiently large, let $T_1$ and $T_2$ be chosen as in \eqref{eq:choose T_1 T_2}, and let $\chi$ be a primitive Dirichlet character of conductor $q\ge 1$. Let $\mathcal L=\log(qT)$ and $\kappa=1+\mathcal L^{-1}$, and let $x_n$ and $y_n$ be complex coefficients supported on integers $n\le M \le T$.Then
\begin{equation}
    \begin{aligned}
        I_L=\mathcal{M} +O\Bigg(
        &q^{1/2}T^{1/2}\mathcal{L}^3 \left\lVert\frac{y_n}{n}\right\rVert_1 \lVert x_n \rVert_1 + q^{1/2}T^{1/2}\log^4(qMT)\mathcal{L}\lVert y_n \rVert_\infty\lVert x_n \rVert_1
        \Bigg),
    \end{aligned}
\end{equation}
where
\begin{equation}
    \mathcal{M} =\frac{\tau(\overline{\chi})}{q}\sum_{k\le M}\frac{\overline{x_k}}{k}\sum_{\frac{kqT}{2\pi}<m\le\frac{kqT}{\pi}}    a(m)e\left(-\frac{m}{qk}\right),
\end{equation}
and
\[
a(m)=\sum_{uvw=m} \Lambda(u)\chi(u)\log(v)\chi(v)\overline{y_w}.
\]
\end{lem}

\begin{proof}
We begin by estimating the error terms $\mathcal{E}_i$ for $i \in \{0,1,2,3\}$. First, note that
\begin{equation}
    \begin{aligned}
        |a(m)| &\leq \sum_{uvw=m} |\Lambda(u)\chi(u)\chi(v)\log(v)\overline{y_w}| \leq \lVert  y_n  \rVert_\infty \sum_{uvw=m}\log(u)\log(v)\leq \lVert  y_n  \rVert_\infty\log^2(m)\tau_3(m).
    \end{aligned}
\end{equation}

Since $J_k$ is a union of at most two intervals of total length $O(qk)$ and $m\asymp qkT$ for all $m\in J_k$, we distinguish two cases. If $qk\le T$, then $m\ll qkT\le T^2$. By the standard divisor bound, for any $\varepsilon>0$,
\[
(\log m)^2\tau_3(m)\ll_\varepsilon m^{\varepsilon/2}\ll T^\varepsilon.
\]
Since $J_k$ contains $O(qk)$ integers, we obtain
\[
\sum_{m\in J_k}|a(m)|
\ll_\varepsilon qkT^\varepsilon\lVert y_n \rVert_\infty.
\]
If $qk>T$, then $qk\gg(qkT)^{1/4}$, so Lemma \ref{lem:6.3-Ng} with $\beta=1/4$ gives
\[
\sum_{m\in J_k}|a(m)|
\ll qk\log^4(qkT)\lVert y_n \rVert_\infty.
\]
Consequently,
\begin{equation}
\begin{aligned}
\mathcal E_0
\ll q^{-1/2}\sum_{k\le M}\frac{|x_k|}{k}
\sum_{m\in J_k}|a(m)| \ll_\varepsilon q^{1/2}
\left(T^\varepsilon+\log^4(qMT)\right)
\lVert x_n \rVert_1\lVert y_n \rVert_\infty.
\label{eq: E0-bound}
\end{aligned}
\end{equation}
All implied constants are independent of $q$ and $\chi$.

To estimate $\mathcal{E}_1$, we notice that
\begin{equation}
    \begin{aligned}
    \sum_{m=1}^{\infty}\frac{|a(m)|}{m^\kappa} &\leq \sum_{m=1}^{\infty}\sum_{\substack{uvw=m\\w\le M}}\frac{\Lambda(u)\log(v)|y_w|}{m^\kappa} =\frac{\zeta'}{\zeta}(\kappa)\zeta'(\kappa)\sum_{w\le M}\frac{|y_w|}{w^\kappa} \ll \mathcal{L}^3\left\lVert\frac{y_w}{w}\right\rVert_1,
    \end{aligned}
\end{equation}
where we use
$\zeta'(\kappa)\asymp-\mathcal{L}^2$ and $\zeta'(\kappa)/\zeta(\kappa)\asymp-\mathcal{L}$. Thus,
\begin{equation}
    \begin{aligned}
    \mathcal{E}_1 \ll q^{1/2}T^{1/2}\mathcal{L}^3 \left\lVert\frac{y_w}{w}\right\rVert_1 \sum_{k\le M}|x_k| \ll q^{1/2}T^{1/2}\mathcal{L}^3 \left\lVert\frac{y_w}{w}\right\rVert_1\lVert x_n \rVert_1.
    \label{eq: E1-bound}
    \end{aligned}
\end{equation}

To estimate $\mathcal{E}_2$, we break up the sum over $m$ into three cases:
\begin{enumerate}
    \item[(1)] $\left| T - \frac{2\pi m}{qk} \right| > T/2$
    \item[(2)] $\sqrt{T} < \left| T - \frac{2\pi m}{qk} \right| \leq T/2$
    \item[(3)] $\left| T - \frac{2\pi m}{qk} \right| \leq \sqrt{T}$.
\end{enumerate}
We denote the pieces corresponding to these cases by $\mathcal{E}_{21}$, $\mathcal{E}_{22}$, and $\mathcal{E}_{23}$, so that
\begin{equation}
    \mathcal{E}_2 = \mathcal{E}_{21} + \mathcal{E}_{22} + \mathcal{E}_{23}.
\end{equation}

In case (1), following the same approach used to estimate $\mathcal{E}_1$, we have
\begin{equation}
    \mathcal{E}_{21} \ll q^{1/2}T^{1/2} \sum_{k\le M}|x_k| \sum_{m=1}^{\infty}\frac{|a(m)|}{m^\kappa} \ll q^{1/2}T^{1/2}\mathcal L^3\left\lVert\frac{y_w}{w}\right\rVert_1\lVert x_n \rVert_1.
    \label{eq: E21-bound}
\end{equation}

For case (2), assume without loss of generality that $\sqrt{T}<\frac{2\pi m}{qk}-T\le T/2$, i.e.,
\[
\frac{qk}{2\pi}(T+\sqrt{T})<m \le\frac{qk}{2\pi}(3T/2).
\]
The case when $\sqrt{T}<T-\frac{2\pi m}{qk}\le T/2$ can be handled similarly. We divide this range of $m$ into dyadic intervals
\[
I_{a,k}= \Big[\frac{qk}{2\pi}(T+2^a\sqrt{T}), \frac{qk}{2\pi}(T+2^{a+1}\sqrt{T}) \Big]
\]
intersected with the range above, where $0\le a\le \lfloor\frac{\log(T/4)}{2\log 2}\rfloor$. There are $O(\log T)$ such intervals. Note that for all $a$ and every $m\in I_{a,k}$, we have $m^\kappa\asymp qkT$.

Moreover, the length of each dyadic interval is $O(2^aqk\sqrt{T})$, while $m\asymp qkT$. Since $k\le M\le T$, we have $2^aqk\sqrt{T}\gg(qkT)^{1/4}$. Thus, \cite[Lemma 6.3]{Ng-discrete}, applied with modulus $1$, gives
\[
\sum_{m\in I_{a,k}}\tau_3(m) \ll 2^aqk\sqrt{T}\log^2(qkT).
\]
We then have
\begin{equation}
\begin{aligned}
    \mathcal{E}_{22}
    &\ll q^{1/2}T^{3/2} \sum_{k\le M}|x_k| \sum_{0\le a\le\frac{\log(T/4)}{2\log 2}} \sum_{m\in I_{a,k}}\frac{|a(m)|}{m^\kappa 2^a\sqrt{T}}\\
    %&\ll q^{-1/2}\sum_{k\le M}\frac{|x_k|}{k}\sum_{0\le a\le\frac12\log_2(T/4)} \sum_{m\in I_{a,k}}\frac{|a(m)|}{2^a}\\
    &\ll q^{-1/2}\lVert y_n \rVert_\infty\sum_{k\le M}\frac{|x_k|}{k}\sum_{0\le a\le\frac{\log(T/4)}{2\log 2}}\frac1{2^a}\sum_{m\in I_{a,k}}\log^2(m)\tau_3(m)\\
    %&\ll q^{-1/2}\lVert y_n \rVert_\infty\sum_{k\le M}\frac{|x_k|}{k}\sum_{0\le a\le\frac12\log_2(T/4)}\frac1{2^a}\left(2^aqk\sqrt{T}\log^4(qMT)\right)\\
    &\ll q^{1/2}T^{1/2}\log^4(qMT)\log T \lVert y_n \rVert_\infty\lVert x_n \rVert_1.
    \label{eq: E22-bound}
\end{aligned}
\end{equation}

In case (3), $\big|T-\frac{2\pi m}{qk}\big|\leq\sqrt{T}$, so for each $k\le M$, we have $m$ in the interval
\begin{equation}
    I_k^{(0)}= \Big[\frac{qk}{2\pi}(T-\sqrt{T}), \frac{qk}{2\pi}(T+\sqrt{T})\Big].
\end{equation}
Since $m\asymp qkT$ and the length of $I_k^{(0)}$ is $\asymp qk\sqrt{T}$,   \cite[Lemma 6.3]{Ng-discrete}, with modulus $1$ and $\beta=1/4$, gives
\[
\sum_{m\in I_k^{(0)}}\tau_3(m) \ll qk\sqrt{T}\log^2(qkT).
\]
Thus, we obtain
\begin{equation}
    \begin{aligned}
        \mathcal{E}_{23} &\ll q^{1/2}T\sum_{k\le M}|x_k|\sum_{m\in I_k^{(0)}}\frac{|a(m)|}{m}\\
        &\ll q^{-1/2}\lVert y_n \rVert_\infty\sum_{k\le M}\frac{|x_k|}{k}\sum_{m\in I_k^{(0)}}\log^2(m)\tau_3(m)\\
        %&\ll q^{1/2}\lVert y_n \rVert_\infty\sum_{k\le M}\frac{|x_k|}{qk}\left(qk\sqrt{T}\log^4(qMT)\right)\\
        &\ll q^{1/2}T^{1/2}\log^4(qMT)\lVert y_n \rVert_\infty\lVert x_n \rVert_1.
        \label{eq: E23-bound}
    \end{aligned}
\end{equation}
Combining (\ref{eq: E21-bound}), (\ref{eq: E22-bound}), and (\ref{eq: E23-bound}) gives
\begin{equation}
    \begin{aligned}
        \mathcal{E}_2 &\ll q^{1/2}T^{1/2}\mathcal{L}^3\left\lVert\frac{y_w}{w}\right\rVert_1 \lVert x_n \rVert_1 + q^{1/2}T^{1/2}\log^4(qMT)\mathcal{L} \lVert y_n \rVert_\infty \lVert x_n \rVert_1.
        \label{eq: E2-bound}
    \end{aligned}
\end{equation}

We can handle $\mathcal{E}_3$ similarly to $\mathcal{E}_2$, with the stationary point now at $m=qkT/\pi$, so we omit the details of this computation.  From (\ref{eq: IL-split-up}) and the bounds (\ref{eq: E0-bound}), (\ref{eq: E1-bound}), and (\ref{eq: E2-bound}), together with the analogous estimate for $\mathcal{E}_3$, we obtain
\begin{equation}
    \begin{aligned}
        I_L=\mathcal{M} +O\Bigg(q^{1/2}T^{1/2}\mathcal{L}^3\left\lVert\frac{y_w}{w}\right\rVert_1\lVert x_n \rVert_1 + q^{1/2}T^{1/2}\log^4(qMT)\mathcal{L} \lVert y_n \rVert_\infty\lVert x_n \rVert_1\Bigg).
    \end{aligned}
\end{equation}
Here the bound for $\mathcal{E}_0$ is absorbed into the second error term.
\end{proof}
With the error terms bounded by Lemma~\ref{lem:6.5}, it remains to estimate the main term $\mathcal{M}$, which we do in the following section.

\section{Evaluation of the main term \texorpdfstring{$\mathcal M$}{M}} \label{sec:main term of left integral}

From this point onward, we assume that
\[
x_k=y_k=0 \qquad\text{whenever }(k,q)>1.
\]
Thus, whenever $x_k$ or $y_k$ is nonzero, we have $(k,q)=1$. This allows us to follow the character decomposition in Section~6.4.2 of \cite{Junxian}.

\subsection{Set up for the main term \texorpdfstring{$\mathcal M$}{M}}

We follow closely the computation in \cite{Junxian}. For each pair $(m,k)$ occurring in $\mathcal M$, write $h=(m,kq)$, $m'=m/h$, and $k'=kq/h$, so that
\[
\frac{m}{kq}=\frac{m'}{k'}, \qquad (m',k')=1.
\]
By character orthogonality,
\[
e\left(-\frac{m}{kq}\right) = \frac{1}{\phi(k')} \sum_{\eta\,(\mathrm{mod}\,k')} \tau(\overline{\eta})\eta(-m').
\]
Every character $\eta$ modulo $k'$ is induced by a unique primitive character $\psi$ of conductor $g\mid k'$. If $\eta$ is induced by $\psi$, then
\[
\tau(\overline{\eta}) = \mu\left(\frac{k'}{g}\right) \overline{\psi}\left(\frac{k'}{g}\right)\tau(\overline{\psi}).
\]
Consequently,
\[
e\left(-\frac{m}{kq}\right) = \frac{1}{\phi(k')}\sum_{g\mid k'}\sideset{}{^*}\sum_{\psi\,(\mathrm{mod}\,g)} \tau(\overline{\psi}) \mu\left(\frac{k'}{g}\right) \overline{\psi}\left(\frac{k'}{g}\right) \psi(-m'),
\]
where the star indicates that the inner sum is restricted to primitive characters.

Before isolating the contribution of $\psi=\overline{\chi}$, note that this character indeed occurs in the decomposition. If $x_k a(m)\ne0$, then $(k,q)=(m,q)=1$. Hence $(h,q)=1$, and therefore 
\[
k'=kq/h
\]
is divisible by $q$. Thus the primitive character $\overline{\chi}$ of conductor $q$ occurs in the $g=q$ term.

To treat the remaining characters, we follow the M\"obius-inversion argument of \cite{Junxian}. For any function $f$ on pairs of positive integers, M\"obius inversion gives
\[
f(m',k') = \sum_{d\mid h}\sum_{e\mid d} \mu\left(\frac{d}{e}\right) f\left(\frac{m}{e},\frac{kq}{e}\right).
\]
Indeed, reversing the order of summation gives
\[
\sum_{e\mid h} f\left(\frac{m}{e},\frac{kq}{e}\right) \sum_{r\mid h/e}\mu(r) = f(m',k'),
\]
since the inner sum vanishes unless $e=h$, in which case it equals $1$.

For any positive integers $a$ and $b$, define
\[
f(a,b) := \frac{1}{\phi(b)} \sum_{g\mid b} \sideset{}{^*}\sum_{\substack{\psi\,(\mathrm{mod}\,g)\\\psi\ne\overline{\chi}}} \tau(\overline{\psi}) \mu\left(\frac bg\right) \overline{\psi}\left(\frac bg\right) \psi(-a).
\]
Applying the preceding M\"obius-inversion identity to this function, we obtain
\begin{align}
f(m',k') &= \sum_{\substack{d\mid m\\d\mid kq}} \sum_{e\mid d} \frac{\mu(d/e)}{\phi(kq/e)} \sum_{g\mid kq/e}\, \sideset{}{^*}\sum_{\substack{\psi\,(\mathrm{mod}\,g)\\\psi\ne\overline{\chi}}} \tau(\overline{\psi}) \mu\left(\frac{kq}{eg}\right) \overline{\psi}\left(\frac{kq}{eg}\right) \psi\left(-\frac me\right) \notag\\
&=
\sum_{g\mid kq}\, \sideset{}{^*}\sum_{\substack{\psi\,(\mathrm{mod}\,g)\\\psi\ne\overline{\chi}}}\tau(\overline{\psi})\sum_{\substack{d\mid m\\d\mid kq}}\psi\left(\frac md\right)\delta(g,kq,d,\psi),
\end{align}
where
\begin{equation}\label{def:delta}
\delta(g,kq,d,\psi) = \sum_{\substack{e\mid d\\e\mid kq/g}}\frac{\mu(d/e)}{\phi(kq/e)}\mu\left(\frac{kq}{eg}\right)\overline{\psi}\left(\frac{kq}{eg}\right)\psi\left(-\frac de\right).
\end{equation}
Here the condition $g\mid kq/e$ is equivalent to $e\mid kq/g$.

Finally, since $x_k$ is supported on integers coprime to $q$, every divisor of $kq$ occurring here can be written uniquely as $g\ell$, where $g\mid k$ and $\ell\mid q$. Combining the contribution of $\psi=\overline{\chi}$ with the expression above, we obtain
\begin{equation}
\mathcal{M}=\mathcal{M}_{\overline{\chi}}+\mathcal{E},
\end{equation}
where
\begin{align}
\mathcal{M}_{\overline{\chi}} &= \frac{\tau(\overline{\chi})}{q} \sum_{k\le M}\frac{\overline{x_k}}{k} \sum_{\frac{kqT}{2\pi}<m\le\frac{kqT}{\pi}} a(m) \frac{ \tau(\chi) \mu\left(\frac{k'}{q}\right) \chi\left(\frac{k'}{q}\right) \overline{\chi}(-m')}{\phi(k')}\mathbf{1}_{q\mid k'}, \label{def:M_chi}\\
\mathcal{E} &= \frac{\tau(\overline{\chi})}{q} \sum_{k\le M}\frac{\overline{x_k}}{k} \sum_{\frac{kqT}{2\pi}<m\le\frac{kqT}{\pi}} a(m) \sum_{\ell\mid q}\sum_{g\mid k} \sideset{}{^*}\sum_{\substack{ \psi\,(\mathrm{mod}\,g\ell)\\
\psi\ne\overline{\chi}}}\tau(\overline{\psi}) \sum_{\substack{d\mid m\\d\mid kq}} \psi\left(\frac{m}{d}\right) \delta(g\ell,kq,d,\psi).
\label{def:E}
\end{align}

To evaluate $\mathcal{M}_{\overline{\chi}}$ and bound $\mathcal{E}$, we need estimates for sums of the form
\[
\sum_{\substack{u\le x\\(u,k)=1}} (\Lambda\chi*(\chi\log))(hu)\psi(u),
\]
where $\psi$ is a primitive Dirichlet character. We therefore establish the following analog of \cite[Lemma~6.8]{Junxian}.

\begin{lem}
\label{lem:6.8}
Let $Q\ge1$. Let $\chi$ be a primitive Dirichlet character of conductor $q\ge 1$, let $\psi$ be a primitive Dirichlet character of conductor $g\le Q$. Let $x\ge2$ be real, and let $h$ and $k$ be integers with $1\le h\le x$ and $k\ge1$. Define
\[
\mathcal K(h,k) := \tau(h)j(h)j(k)(1+\log k)^2(1+\log h)^4, \qquad j(n) :=\prod_{p\mid n}\left(1+10p^{-1/2}\right).
\]
Then
\begin{equation}\label{eq:lemma-6.8-main}
\sum_{\substack{u\le x\\(u,k)=1}}
(\Lambda\chi*(\chi\log))(hu)\psi(u)
=
R(x,h,k,\psi)+\mathcal{E}(x,h,k,\psi),
\end{equation}
where
\[
R(x,h,k,\psi) =
\begin{cases}
\chi(h)W_0(qk) x \Big( \frac12(\log x)^2 +C_1(h,qk)\log x +C_0(h,qk) \Big), & \psi=\overline{\chi},\\[3mm] 
0, & \psi\ne\overline{\chi},
\end{cases}
\]
\[
W_0(qk)=\prod_{p\mid qk}\left(1-\frac1p\right), \qquad W_1(qk)=\sum_{p\mid qk}\frac{\log p}{p -1}, \qquad W_2(qk)=\sum_{p\mid qk}\frac{p(\log p)^2}{(p-1)^2},
\]
and
\[
C_h = (\log h)^2 -\frac12\sum_{p^v\parallel h}v(v+1)(\log p)^2,
\qquad
D_{h,qk} = \sum_{\substack{p^v\parallel h\\p\nmid qk}} \frac{v(\log p)^2}{p-1}.
\]
%The notation $p^v\parallel h$ means  $v$ is the exact exponent of $p$ in $h$. 
Moreover,
\begin{align}
C_1(h,qk) &= 2\log h-1-\gamma_E-W_1(qk),\notag\\
C_0(h,qk) &= -C_1(h,qk) +\gamma_E^2-\gamma_E W_1(qk) -\frac{1}{2}W_1(qk)^2 +\frac{3}{2}W_2(qk)
+3\gamma_1+C_h-D_{h,qk}.
\label{eq:lemma-6.8-coefficients}
\end{align}
%Here $\gamma_E$ is Euler's constant and $\gamma_1$ is the first Stieltjes constant. 
In particular, $R(x,h,k,\psi)=0$ unless $\psi=\overline{\chi}$ and $(h,q)=1$. The error term $\mathcal{E}(x,h,k,\psi)$ satisfies the following estimates.

\smallskip
{\rm \noindent\textbf{Case I: Classical zero-free region.}}
Fix $A>0$ and suppose that
\[
q\le(\log x)^A,
\qquad
Q\le\exp(2\sqrt{\log x}).
\]
Let $R_0\ge qQ$ satisfy
\[
\exp(\sqrt{\log x})\le R_0\le\exp(3\sqrt{\log x}).
\]
If there is an exceptional primitive character at the
Landau--Page cutoff $R_0$, choose a prime divisor $B$ of its
conductor such that $B\nmid q$. Such a prime exists for all
sufficiently large $x$ by Siegel's theorem. If there is no
exceptional character, set $B=1$. Suppose that $(g,B)=1$.

Then there exists $c=c(A)>0$ such that, for all sufficiently
large $x$,
\[
\mathcal E(x,h,k,\psi)
\ll_A
\mathcal K(h,k)x\exp(-c\sqrt{\log x}).
\]
%uniformly in $q,\chi,g,\psi,h,k$ and $R_0$ under the stated conditions. 
The threshold for $x$ is ineffective because we use Siegel's theorem to choose $B$.

\smallskip
{\rm \noindent\textbf{Case II: Fixed zero-free half-plane.}}
Let $0<\delta\le1/2$, and assume that every primitive Dirichlet $L$-function is zero-free in the half-plane $\Re(s)>1-\delta.$ Fix $A>0$ and $0<\varepsilon<\delta$, and suppose that
\[
q\le x^A,
\qquad
Q\le x.
\]
Then
\[
\mathcal E(x,h,k,\psi)
\ll_{A,\delta,\varepsilon}
\mathcal K(h,k)x^{1-\delta+\varepsilon}.
\]
%uniformly in $q,\chi,g,\psi,h$, and $k$.
\end{lem}

To establish Lemma \ref{lem:6.8}, we first record the following lemmas which are purely arithmetic and hold independently of the conductor $q$. For the proofs, see Lemmas 6.9 and 6.10 of \cite{Junxian}.

\begin{lem}[Lemma~6.9 of \cite{Junxian}]\label{lem:decom-convo}
Let $j,D\in\mathbb{N}$ and let $f_1,\dots,f_j$ be arithmetic functions. For each factorization $D=\prod_{i=1}^j d_i$, define $D_i=\prod_{u=1}^{j-i}d_u$ for $1\le i\le j-1$ and $D_j=1$. Then we have the following identities:
\begin{align}
\sum_{\substack{m\le X\\(m,k)=1}}(f_1*\dots*f_j)(mD) &= \sum_{d_1\dots d_j=D}\sum_{\substack{m_1\cdot m_2\cdots m_j\le X\\(m_i,kD_i)=1}}f_1(m_1d_j)f_2(m_2d_{j-1})\dots f_j(m_jd_1),\\
\sum_{(m,k)=1}\frac{(f_1*\dots*f_j)(mD)}{m^s} &= \sum_{d_1\dots d_j=D}\prod_{i=1}^j\sum_{(m_i,kD_i)=1}\frac{f_i(m_id_{j-i+1})}{m_i^s},
\end{align}
where the second identity holds whenever the Dirichlet series converge absolutely.
\end{lem}

\begin{lem}[Lemma~6.10 of \cite{Junxian}]\label{lem:perron}
Let $f(s)=\sum_{n=1}^{\infty}a_n n^{-s}$ be a Dirichlet series with abscissa of absolute convergence $\sigma_a$. Let
\begin{equation}
B(\sigma)=\sum_{n=1}^{\infty}\frac{|a_n|}{n^\sigma},
\end{equation}
for $\sigma>\sigma_a$. Then, for $b>\sigma_a$, $x\ge2$, $U\ge2$, and $H\ge2$, we have
\begin{equation}
\sum_{n\le x}a_n=\frac{1}{2\pi i}\int_{b-iU}^{b+iU}f(s)\frac{x^s}{s}\,\mathrm{d}s+O\Bigg(\sum_{x-x/H\le n\le x+x/H}|a_n|\Bigg)+O\left(\frac{x^bHB(b)}{U}\right).
\end{equation}
\end{lem}

\subsection{Proof of Lemma \ref{lem:6.8}}

We begin with Perron's formula in both cases. Under the classical zero-free region, the condition $(g,B)=1$ keeps the exceptional character out of the auxiliary twist, so we can move the contour to the left of $1$ by a distance of order $(\log x)^{-1/2}$. On the other hand, a fixed zero-free half-plane lets us move it farther, to $\Re(z)=1-\delta_0$ for any fixed $0<\delta_0<\delta$, giving a power saving. The same residue calculation supplies the main term in both cases.

Take $\omega=1+1/\log x$ and $1\le h\le x$. Since $\Lambda$ is supported on prime powers and $\Lambda(p^r)=\log p$, applying Lemma~\ref{lem:decom-convo} and dropping the coprimality restrictions gives
\begin{align}
\sum_{u\ge1}\frac{|(\Lambda\chi*(\chi\log))(hu)\psi(u)|}{u^\omega}
&\le \sum_{ab=h}\left((\log b)\zeta(\omega)-\zeta'(\omega)\right)\sum_{d\ge1}\frac{\Lambda(ad)}{d^\omega}.
\end{align}
For $a=1$, the inner sum satisfies
\[
\sum_{d\ge1}\frac{\Lambda(d)}{d^\omega}=-\frac{\zeta'}{\zeta}(\omega)\ll\log x.
\]
For $a=p^\ell$ with $\ell\ge1$, only $d=p^r$ contribute, and hence
\begin{align}
\sum_{d\ge1}\frac{\Lambda(p^\ell d)}{d^\omega} &=(\log p)\sum_{r\ge0}p^{-r\omega} \ll\log p.
\end{align}
For all other $a$, the inner sum vanishes. Moreover,
\[
\sum_{p^\ell\mid h}\log p=\sum_{p\mid h}v_p(h)\log p=\log h.
\]
Since $h\le x$, we have $\log b\le\log x$, while $\zeta(\omega)\ll\log x$ and $-\zeta'(\omega)\ll(\log x)^2$. Consequently,
\begin{align}
\sum_{u\ge1}\frac{|(\Lambda\chi*(\chi\log))(hu)\psi(u)|}{u^\omega}
\ll(\log x)^2(\log x+\log h)\ll(\log x)^3.
\label{eq:absolute-log-sharpened}
\end{align}

Using $4\le U\le x^2$ and taking $b=\omega$ and $H=\sqrt U$ in Lemma~\ref{lem:perron}, we obtain
\begin{multline}
\sum_{\substack{u\le x\\(u,k)=1}}(\Lambda\chi*(\chi\log))(hu)\psi(u)
=\frac{1}{2\pi i}\int_{\omega-iU}^{\omega+iU}A(z)x^z\frac{dz}{z}\\
+O\Big(\sum_{x-x/\sqrt U\le u\le x+x/\sqrt U}|(\Lambda\chi*(\chi\log))(hu)\psi(u)|\Big)
+O\Big(\frac{x(\log x)^3}{\sqrt U}\Big),
\end{multline}
where
\[
A(z)=A(z;h,k,\psi):=\sum_{\substack{u\ge1\\(u,k)=1}}\frac{(\Lambda\chi*(\chi\log))(hu)\psi(u)}{u^z}.
\]
Here we used \eqref{eq:absolute-log-sharpened} and $x^\omega\ll x$.

To estimate the first error term, recall that $(\Lambda*1)(n)=\log n$. Since $\chi$ is completely multiplicative, we have
\begin{align}
|(\Lambda\chi*(\chi\log))(n)|
&\le\sum_{d\mid n}\Lambda(d)\log(n/d)
\le(\log n)\sum_{d\mid n}\Lambda(d)
=(\log n)^2.
\label{subs1}
\end{align}
Consequently, given $h\le x$ and $4\le U\le x^2$, we obtain %, using Lemma 6.11
\begin{align}
\sum_{x-x/\sqrt U\le u\le x+x/\sqrt U}|(\Lambda\chi*(\chi\log))(hu)\psi(u)|
&\le\sum_{x-x/\sqrt U\le u\le x+x/\sqrt U}(\log(hu))^2 \ll \frac{x(\log x)^2}{\sqrt{U}}.
\end{align}
 Combining the two Perron error terms therefore gives
\begin{align}
\sum_{\substack{u\le x\\(u,k)=1}}(\Lambda\chi*(\chi\log))(hu)\psi(u)
&=\frac{1}{2\pi i}\int_{\omega-iU}^{\omega+iU}A(z)x^z\frac{dz}{z}
+O\left(\frac{x(\log x)^3}{\sqrt U}\right).
\label{eq:perron-log-convolution}
\end{align}
All implied constants are absolute and independent of $h,k,g, \psi, \chi$ and $q$.

\subsubsection{Decomposition of convolutions}

For $\Re(z)>1$, applying Lemma~\ref{lem:decom-convo} and using the complete multiplicativity of the Dirichlet characters $\chi$ and $\psi$, we obtain
\begin{align}
A(z)
&=\chi(h)\sum_{ab=h}
\sum_{\substack{c\ge1\\(c,ak)=1}}\frac{\chi(c)\psi(c)\log(bc)}{c^z}
\sum_{\substack{d\ge1\\(d,k)=1}}\frac{\Lambda(ad)\chi(d)\psi(d)}{d^z}\\
&=:\chi(h)\sum_{ab=h}A_1(z;a,b)A_2(z;a).
\label{eq:A-log-decomposition}
\end{align}
Here
\begin{align}
A_1(z;a,b)
&=\sum_{\substack{c\ge1\\(c,ak)=1}}\frac{\chi(c)\psi(c)\log(bc)}{c^z},
\end{align}
and
\begin{equation}
A_2(z;a)=
\begin{cases}
\displaystyle\sum_{\substack{d\ge1\\(d,k)=1}}\frac{\Lambda(d)\chi(d)\psi(d)}{d^z},
& a=1,\\[6pt]
\displaystyle(\log p)\sum_{r=0}^{\infty}\frac{\chi(p)^r\psi(p)^r}{p^{rz}},
& a=p^\ell,\ p\nmid k,\\[6pt]
\log p,
& a=p^\ell,\ p\mid k,\\[4pt]
0,
& \text{otherwise}.
\end{cases}
\end{equation}

Splitting $\log(bc)=\log b+\log c$, we have
\begin{align}
A_1(z;a,b)
&=(\log b)\sum_{\substack{c\ge1\\(c,ak)=1}}\frac{\chi(c)\psi(c)}{c^z}
+\sum_{\substack{c\ge1\\(c,ak)=1}}\frac{\chi(c)\psi(c)\log c}{c^z}.
\end{align}

We introduce the following notation, adapted from (6.46)--(6.49) of \cite{Junxian}:
\begin{align}
\eta(z;p,\ell,\psi)&=\sum_{r=0}^{\infty}\frac{\Lambda(p^{\ell+r})\chi(p^r)\psi(p^r)}{p^{rz}},\\
\Phi(z;k,\chi\psi)&=\prod_{p\mid k}(1-\chi(p)\psi(p)p^{-z}),\label{finite euler product}\\
G(z;\psi)&=\sum_{d\ge1}\frac{\Lambda(d)\chi(d)\psi(d)}{d^z}=-\frac{L'}{L}(z,\chi\psi)=\sum_p\eta(z;p,0,\psi),\\
\eta(z;k,\psi)&=\sum_{p\mid k}\eta(z;p,0,\psi).
\end{align}
In particular, for $\Re(z)>1$,
\[
\eta(z;p,\ell,\psi)
=\frac{\log p}{1-\chi(p)\psi(p)p^{-z}}
\quad(\ell\ge1),
\qquad
\eta(z;p,0,\psi)
=\frac{\chi(p)\psi(p)p^{-z}\log p}
{1-\chi(p)\psi(p)p^{-z}}.
\]
By the Euler product, we have
\[
\sum_{\substack{c\ge1\\ (c,ak)=1}}\frac{\chi(c)\psi(c)}{c^{z}}
=L(z,\chi\psi)\Phi(z;ak,\chi\psi).
\]
Consequently,
\begin{align}
A_1(z;a,b)
&=(\log b)L(z,\chi\psi)\Phi(z;ak,\chi\psi)
-\frac{d}{dz}\left\{L(z,\chi\psi)\Phi(z;ak,\chi\psi)\right\}.
\label{eq:A_1}
\end{align}

Substituting this expression and the corresponding cases of $A_2(z;a)$ into \eqref{eq:A-log-decomposition}, we obtain
\begin{align}
A(z)
&=\chi(h)\left[(\log h)L(z,\chi\psi)\Phi(z;k,\chi\psi)
-\frac{d}{dz}\left\{L(z,\chi\psi)\Phi(z;k,\chi\psi)\right\}\right]
\bigl(G(z;\psi)-\eta(z;k,\psi)\bigr)\notag\\
&+\chi(h)\sum_{\substack{p^\ell\mid h\\p\nmid k}}
\left[\log\left(\frac{h}{p^\ell}\right)L(z,\chi\psi)\Phi(z;p^\ell k,\chi\psi)
-\frac{d}{dz}\left\{L(z,\chi\psi)\Phi(z;p^\ell k,\chi\psi)\right\}\right]
\eta(z;p,\ell,\psi)\notag\\
&+\chi(h)\sum_{\substack{p^\ell\mid h\\p\mid k}}
\left[\log\left(\frac{h}{p^\ell}\right)L(z,\chi\psi)\Phi(z;p^\ell k,\chi\psi)
-\frac{d}{dz}\left\{L(z,\chi\psi)\Phi(z;p^\ell k,\chi\psi)\right\}\right]
\Lambda(p^\ell)\notag\\
&\eqqcolon B_1(z)+B_2(z)+B_3(z).
\label{eq:A-log-final}
\end{align}

\subsubsection{Estimates for the Dirichlet series components}
\label{section:estimates}

Recall that
\[
G(z;\psi)=-\frac{L'}{L}(z,\chi\psi).
\]
The functions $G(z;\psi)$ and $L(z,\chi\psi)$ are holomorphic at $z=1$ unless $\chi\psi$ is principal, equivalently unless $\psi=\overline{\chi}$. In the latter case, both have at most a simple pole at $z=1$. Since the decomposition \eqref{eq:A-log-final} also involves derivatives of $L(z,\chi\psi)\Phi(z;\cdot,\chi\psi)$, it follows that $A(z)$ has a pole at $z=1$ of order at most three.

We now establish the estimates required to shift the contour, treating separately the classical zero-free region and the fixed zero-free half-plane.

\begin{enumerate}

\item \textbf{Case I: Classical zero-free region.}

Fix $A>0$ and suppose that
\[
q\le(\log x)^A, \qquad Q\le\exp(2\sqrt{\log x}).
\]
Let $R_0\ge qQ$ be a conductor cutoff with $\log R_0\asymp\sqrt{\log x}$, where the comparison constants are fixed. Such a cutoff exists for sufficiently large $x$, since $\log(qQ)\le A\log\log x+2\sqrt{\log x}$. The primitive character inducing $\chi\psi$ has conductor dividing $qg\le qQ$, so the Landau--Page theorem at cutoff $R_0$ applies to every twist under consideration.

Suppose that there is an exceptional primitive quadratic character at cutoff $R_0$, and let $r$ and $\beta$ be its conductor and exceptional real zero, respectively. Then
\[
1-\beta\ll\frac{1}{\log R_0}\ll(\log x)^{-1/2}.
\]
We claim that $r$ has a prime divisor that does not divide $q$. To see this, recall that a primitive quadratic character has conductor $r=|D|$ for a fundamental discriminant $D$. Such a discriminant is either $D=d$, where $d$ is squarefree and $d\equiv1\pmod 4$, or $D=4d$, where $d$ is squarefree and $d\equiv2$ or $3\pmod 4$. Consequently,
\[
r=2^e r_{\mathrm{odd}},
\qquad e\in\{0,2,3\},
\]
where $r_{\mathrm{odd}}$ is odd and squarefree. If every prime divisor of $r$ divided $q$, then each prime in $r_{\mathrm{odd}}$ would occur in $q$, and squarefreeness would give $r_{\mathrm{odd}}\mid q$. We would therefore have $r\le 8q\le 8(\log x)^A$. Taking $\eta=1/(4A)$ in Siegel's theorem (see \cite[Corollary~11.15]{Montgomery-Vaughan}) would give
\[
1-\beta \ge c(\eta)(8q)^{-\eta}  \gg_A(\log x)^{-1/4},
\]
where $c(\eta)>0$ is the constant in Siegel's bound. This contradicts the upper bound for $1-\beta$ whenever $x\ge x_0(A)$, uniformly in $q\le(\log x)^A$. The threshold $x_0(A)$ is ineffective because it depends on the constant in Siegel's theorem.

We may therefore choose and fix $B=B(q,R_0)$ to be a prime divisor of $r$ with $B\nmid q$. If there is no exceptional character among the primitive characters of conductor at most $R_0$, set $B=1$. For every $\psi$ with $(g,B)=1$, we then have $(qg,B)=1$. If an exceptional character exists, then $B\mid r$ and $B\nmid qg$, so $r\nmid qg$. The primitive character inducing $\chi\psi$ has conductor dividing $qg$, so it is nonexceptional. Hence $L(z,\chi\psi)$ is zero-free in the region
\[
\Re z\ge 1-\frac{2c}{\log\bigl(R_0(|\Im (z)|+2)\bigr)},
\]
where $c>0$ is a sufficiently small absolute constant. The only possible pole in this region is at $z=1$, which occurs when $\psi=\overline{\chi}$.

Let $2 \le U\le\exp(C\sqrt{\log x})$ be a parameter to be chosen later, where $C>0$ is fixed, and put
\[
\mathcal L_U=\log \bigl(R_0(U+3)\bigr), \qquad \sigma_0(U)=1-\frac{c}{\mathcal L_U}.
\]
Since $\log R_0\asymp\sqrt{\log x}$, we have $\mathcal L_U\asymp\sqrt{\log x}$. On the shifted vertical segment $\Re(z)=\sigma_0(U)$, $|\Im (z)|\le U$, and on the horizontal segments $\Im(z)=\pm U$, $\sigma_0(U)\le\Re(z) \le\omega$, the standard estimates in the classical zero-free region give
\begin{align}
&(1)\quad L(z,\chi\psi)\ll \mathcal L_U,\notag\\
&(2)\quad L'(z,\chi\psi)\ll \mathcal L_U^2,\notag\\
&(3)\quad G(z;\psi)=-\frac{L'}{L}(z,\chi\psi) \ll \mathcal L_U^2.
\label{eq:L-bounds-case-I}
\end{align}
The bound for $L'$ follows from Cauchy's integral formula. Each of these segments stays a distance $\gg\mathcal L_U^{-1}$ from the possible pole at $z=1$, whose contribution is handled in the residue computation. The implied constants are effective and uniform in $q,\chi,g,\psi$. The threshold for $x$ is ineffective because the choice of $B$ uses Siegel's theorem.

\medskip
\item \textbf{Case II: Fixed zero-free half-plane.}

Suppose that, for some fixed $0<\delta\le 1/2$, every primitive Dirichlet $L$-function is zero-free in $\Re(z)>1-\delta$. The same zero-free region holds for $L(z,\chi\psi)$, since the additional Euler factors of an imprimitive character are nonvanishing in $\Re(z) >0$. The only possible pole is at $z=1$ when $\psi=\overline{\chi}$. Fix $0<\delta_0<\delta$ and put
\[
\sigma_0(U)=1-\delta_0.
\]

We first establish bounds for the integrands on the shifted vertical segment and the two horizontal segments.

\begin{lem}
Let $0<\delta\le 1/2$, and suppose that every primitive Dirichlet $L$-function is zero-free in $\Re(s)>1-\delta$. Fix $0<\delta_0<\delta$, and let $\xi$ be a Dirichlet character modulo $N$, not necessarily primitive. Then, for every $\varepsilon>0$,
\[
L(s,\xi),\,L'(s,\xi) \ll_{\delta,\delta_0,\varepsilon}\bigl(N(|t|+3)\bigr)^\varepsilon, \qquad
\frac{L'}{L}(s,\xi) \ll_{\delta,\delta_0}\log\bigl(N(|t|+3)\bigr),
\]
uniformly for $\Re(s)\ge1-\delta_0$ and $|s-1|\ge\delta_0/2$, with implied constants independent of $N$ and $\xi$.
\end{lem}

\begin{proof}
We first suppose that $\xi$ is primitive and put $C(t)=N(|t|+3)$. To remove the possible pole at $s=1$, define
\[
F(s)=
\begin{cases}
L(s,\xi),&\xi\text{ is nonprincipal},\\
\dfrac{s-1}{s+1}\zeta(s),&\xi\text{ is principal}.
\end{cases}
\]
By hypothesis, $F$ is holomorphic and zero-free in $\Re(s)>1-\delta$. We choose the analytic branch of $\log F$ agreeing with the Euler-product logarithm for $\Re(s)>1$, with the corresponding adjustment in the principal case.

Choose fixed radii $1+\delta_0<r_1<r_2<r_3<1+\delta$ depending only on $\delta$ and $\delta_0$. Since $2-r_3>1-\delta$, the disk $|w-(2+it)|\le r_3$ lies entirely in the zero-free half-plane. The standard convexity bound, together with the bounds for $\Re(w)\ge1$, gives
\[
\max_{|w-(2+it)|\le r_3}\Re(\log F(w)) = \max_{|w-(2+it)|\le r_3}\log|F(w)| \ll_{\delta,\delta_0}\log C(t).
\]
Here $|\Im(w)|+3\asymp |t|+3$, and in the principal case the factor $(w-1)/(w+1)$ removes the pole of $\zeta(w)$ at $w=1$. Moreover, $\log F(2+it)=O(1)$ by absolute convergence. Applying the Borel--Carath\'eodory theorem \cite[p.~175]{T-theory-of-functions} with outer radius $r_3$ and inner radius $r_2$, we obtain
\[
\max_{|w-(2+it)|\le r_2}|\log F(w)|
\ll_{\delta,\delta_0}\log C(t).
\]
Since $\log F(w)=O(1)$ for $\Re(w)\ge3/2$, Hadamard's three-circles theorem \cite[p.~172]{T-theory-of-functions}, applied with radii $1/2$, $r_1$, and $r_2$, gives
\[
\max_{|w-(2+it)|\le r_1}|\log F(w)| \ll_{\delta,\delta_0}(\log C(t))^\theta, \qquad \theta=\frac{\log(2r_1)}{\log(2r_2)}<1.
\]

Exponentiating this estimate gives, for every $\varepsilon>0$,
\[
F(s)\ll_{\delta,\delta_0,\varepsilon}C(t)^\varepsilon.
\]
Moreover, since $r_1>1+\delta_0$, Cauchy's formula applied to $\log F$ on circles of fixed radius depending only on $\delta$ and $\delta_0$ yields
\[
\frac{F'}{F}(s)=(\log F)'(s) \ll_{\delta,\delta_0}(\log C(t))^\theta \ll_{\delta,\delta_0}\log C(t).
\]
Both estimates hold uniformly for $1-\delta_0\le\Re(s)\le2$.

For $\Re(s)>2$, the estimates follow from absolute convergence. In the principal case, we recover $\zeta(s)=(s+1)F(s)/(s-1)$. Since $|s-1|\ge\delta_0/2$, the rational factor and its logarithmic derivative are $O_{\delta_0}(1)$. To bound $L'$ in the primitive case, use the bound for $L$ with exponent $\varepsilon/2$ in $L'=L(L'/L)$.

For an imprimitive character $\xi$ modulo $N$, let $\xi^*$ denote the inducing primitive character with conductor $N^*$ and write
\[
L(s,\xi)=L(s,\xi^*)P(s),\qquad P(s)=\prod_{\substack{p\mid N,\,p\nmid N^*}}(1-\xi^*(p)p^{-s}).
\]
Since $\Re(s)\ge1-\delta_0>1/2$, we have
\[
|P(s)|+|P(s)|^{-1} \ll_{\delta_0,\varepsilon}N^\varepsilon, \qquad \frac{P'}{P}(s)\ll_{\delta_0}\log N.
\]
Applying the bounds for $L(s,\xi^*)$ and $P(s)$ with exponent $\varepsilon/2$ gives the asserted bound for $L(s,\xi)$. Logarithmic differentiation gives the bound for $L'/L$. As in the primitive case, applying the bound for $L(s,\xi)$ with exponent $\varepsilon/2$ then gives the bound for $L'$.
\end{proof}

Put
\[
T_g=qg(U+3).
\]
On the shifted vertical segment, $|z-1|\ge\delta_0$, and on the horizontal segments, $|z-1|\ge U$. Applying the preceding lemma to $\chi\psi$ modulo $qg$, we therefore obtain, uniformly on these segments,
\begin{align}
&(1)\quad L(z,\chi\psi)
\ll_{\delta,\delta_0,\varepsilon}T_g^\varepsilon,\notag\\
&(2)\quad L'(z,\chi\psi)
\ll_{\delta,\delta_0,\varepsilon}T_g^\varepsilon,\notag\\
&(3)\quad G(z;\psi)=-\frac{L'}{L}(z,\chi\psi)
\ll_{\delta,\delta_0}\log T_g.
\label{eq:L-bounds-case-II}
\end{align}
The implied constants are independent of $q$, $\chi$, $g$, and $\psi$.

\end{enumerate}

\medskip

In either case, the rectangle
\[
\sigma_0(U)\le\Re(z)\le\omega,\qquad |\Im(z)|\le U,
\]
contains no zeros of $L(z,\chi\psi)$. The finite Euler factors are nonvanishing for $\Re(z)>0$, and the rectangle lies in $\Re(z)>1/2$. Thus the only possible pole of $A(z)x^z/z$ inside the rectangle is at $z=1$. Shifting the line of integration in \eqref{eq:perron-log-convolution} to $\Re(z)=\sigma_0(U)$, we obtain
\begin{align}
\frac{1}{2\pi i}\int_{\omega-iU}^{\omega+iU} A(z)x^z\frac{dz}{z}
&=\operatorname*{Res}_{z=1}\left(A(z)\frac{x^z}{z}\right) +\frac{1}{2\pi i}\int_{\sigma_0(U)-iU}^{\sigma_0(U)+iU} A(z)x^z\frac{dz}{z}\notag\\
&\quad+\frac{1}{2\pi i} \left(\int_{\sigma_0(U)+iU}^{\omega+iU} +\int_{\omega-iU}^{\sigma_0(U)-iU} \right)A(z)x^z\frac{dz}{z}.
\label{eq:contour-shift-log}
\end{align}

Combining both cases, we have, on the shifted vertical segment and the two horizontal segments,
\begin{align}
|L(z,\chi\psi)|\ll\mathcal M_U,\qquad
|L'(z,\chi\psi)|\ll\mathcal D_U,\qquad
|G(z;\psi)|\ll\mathcal H_U,
\label{eq:L-bounds-both-cases}
\end{align}
where
\[
(\mathcal M_U,\mathcal D_U,\mathcal H_U)=
\begin{cases}
(\mathcal L_U,\mathcal L_U^2,\mathcal L_U^2),
&\text{in Case I},\\[2mm]
(T_g^\varepsilon,T_g^\varepsilon,\log T_g),
&\text{in Case II}.
\end{cases}
\]
The implied constants are uniform in $q,\chi,g,\psi$. They may depend on $A$ and the fixed cutoff parameters in Case~I, and on $\delta,\delta_0,\varepsilon$ in Case~II.

We now estimate the finite Euler factor $\Phi(z;m,\chi\psi)$ and its derivative $\Phi'(z;m,\chi\psi)$. Since $\Re(z)\ge\sigma_0(U)>1/2$ in both cases, we have
\[
|\Phi(z;m,\chi\psi)|\le j(m),
\]
where, as in \cite[(6.36)]{Junxian},
\[
j(m)=\prod_{p\mid m}(1+10p^{-1/2}).
\]
Differentiating the Euler product gives
\[
\Phi'(z;m,\chi\psi)=\Phi(z;m,\chi\psi)\sum_{p\mid m}\frac{\chi(p)\psi(p)(\log p)p^{-z}}{1-\chi(p)\psi(p)p^{-z}}.
\]
Since $\Re(z)>1/2$, we have
\[
|1-\chi(p)\psi(p)p^{-z}| \ge 1-p^{-\Re(z)}\ge 1-2^{-1/2}.
\]
Consequently,
\[
|\Phi'(z;m,\chi\psi)|
\ll j(m)\sum_{p\mid m}(\log p)p^{-\Re(z)}\ll j(m)\log m.
\]

Expanding the derivative in \eqref{eq:A_1} and using $ab=h$, we obtain, on the three shifted segments in either case,
\begin{align}
|A_1(z;a,b)| &\ll j(ak)\left(\mathcal M_U\log b+\mathcal D_U +\mathcal M_U\log(ak)\right)\notag\\
&\ll j(ak)\left(\mathcal D_U+\mathcal M_U\log(hk)\right).
\label{eq:A1-both-cases}
\end{align}
Finally, uniformly for $\Re(z)>1/2$ and $\ell\ge1$, we have
\[
|\eta(z;p,\ell,\psi)|=\left|\frac{\log p}{1-\chi(p)\psi(p)p^{-z}}\right|\ll\log p
\]
and
\[
|\eta(z;k,\psi)|\le\sum_{p\mid k}
\left|\frac{\chi(p)\psi(p)p^{-z}\log p}{1-\chi(p)\psi(p)p^{-z}}\right|\ll\sum_{p\mid k}\log p\le\log k.
\]

\subsubsection{Estimates for \texorpdfstring{$B_1$}{B1},
\texorpdfstring{$B_2$}{B2}, and \texorpdfstring{$B_3$}{B3}}
Recall the definition of $B_1, B_2$, and $B_3$ in \eqref{eq:A-log-final}. We apply the estimates from Section \ref{section:estimates} on the shifted vertical segment and the two horizontal segments.

For the first term, we have
\begin{align}
B_1(z) &=\chi(h)A_1(z;1,h) \bigl(G(z;\psi)-\eta(z;k,\psi)\bigr)\\
&\ll j(k) \left( \mathcal D_U+\mathcal M_U\log(hk) \right) \left( \mathcal H_U+\log k \right).
\label{bd B1}
\end{align}

For the second term, using
$j(p^\ell k)\le j(h)j(k)$ and
$|\eta(z;p,\ell,\psi)|\ll\log p$, we obtain
\begin{align}
B_2(z) &\ll j(h)j(k) \left( \mathcal D_U+\mathcal M_U\log(hk) \right) \sum_{p^\ell\mid h}\log p \notag\\
&\ll j(h)j(k)(\log h) \left( \mathcal D_U+\mathcal M_U\log(hk) \right).
\label{bd B2}
\end{align}
Here we used $\sum_{p^\ell\mid h}\log p = \sum_{p\mid h}v_p(h)\log p =\log h.$

Similarly, for the third term,
\begin{align}
B_3(z) &=\chi(h) \sum_{\substack{p^\ell\mid h,\, p\mid k}} A_1\left(z;p^\ell,\frac{h}{p^\ell}\right) \Lambda(p^\ell)\notag\\
&\ll
j(h)j(k) \left( \mathcal D_U+\mathcal M_U\log(hk) \right) \sum_{\substack{p^\ell\mid h,\, p\mid k}} \log p.
\end{align}
Since $\sum_{\substack{p^\ell\mid h, \, p\mid k}}\log p \le \sum_{p^\ell\mid h}\log p =\log h,$
we obtain
\begin{align}
B_3(z) &\ll j(h)j(k)(\log h) \left( \mathcal D_U+\mathcal M_U\log(hk) \right).
\label{bd B3}
\end{align}
If $(h,k)=1$, the sum defining $B_3$ is empty. In particular, both $B_2$ and $B_3$ vanish when $h=1$.

Thus, combining the three estimates, we obtain
\begin{align}
|A(z)| = |B_1(z)+B_2(z)+B_3(z)| &\ll j(h)j(k) \left( \mathcal D_U+\mathcal M_U\log(hk) \right) \left( \mathcal H_U+\log(hk) \right).
\label{eq:A-log-uniform-bound}
\end{align}
In particular, in Case I this gives
\begin{align}
|A(z)| \ll j(h)j(k)\mathcal L_U \left(\mathcal L_U+\log(hk) \right) \left( \mathcal L_U^2+\log(hk) \right).
\label{eq:B-combined-classical}
\end{align}
In Case~II, for every fixed $\varepsilon>0$, we obtain
\begin{align}
|A(z)| &\ll_{\delta,\delta_0,\varepsilon} j(h)j(k)T_g^\varepsilon \left(1+\log(hk)\right) \left(\log T_g+\log(hk)\right).
\label{eq:B-combined-QRH}
\end{align}

\subsubsection{Estimates for the vertical and horizontal integrals in \eqref{eq:contour-shift-log}}

We now estimate the three shifted integrals in
\eqref{eq:contour-shift-log}. For convenience, put
\[
\mathcal K(h,k)=\tau(h)j(h)j(k)
(1+\log k)^2(1+\log h)^4.
\]

\begin{enumerate}
\item \textbf{Case I: Classical zero-free region.}
On the horizontal segments, $z=\sigma\pm iU$, where $\sigma_0(U)\le\sigma\le\omega$. Since $|z|\ge U$, $x^\omega\ll x$, and $\omega-\sigma_0(U)\ll1$, the bound \eqref{eq:B-combined-classical} gives
\begin{align}
\int_{\sigma_0(U)}^\omega |A(\sigma\pm iU)| \frac{x^\sigma}{|\sigma\pm iU|}\,d\sigma &\ll\mathcal K(h,k)\frac{x\mathcal L_U^4}{U}.
\label{eq:horizontal-log-bound}
\end{align}
Here we used
\[
\left(\mathcal L_U+\log(hk)\right) \left(\mathcal L_U^2+\log(hk)\right) \ll \mathcal L_U^3(1+\log h)^2(1+\log k)^2.
\]

For the vertical integral, since $\sigma_0(U)>1/2$ and
\[
\int_{-U}^U\frac{dt}{|\sigma_0(U)+it|} \ll\log(U+3)\le\mathcal L_U,
\]
we similarly obtain
\begin{align}
\left|\int_{\sigma_0(U)-iU}^{\sigma_0(U)+iU} A(z)x^z\frac{dz}{z}\right|\ll\mathcal K(h,k)x^{\sigma_0(U)} \mathcal L_U^5 =\mathcal K(h,k)x\mathcal L_U^5 \exp\left(-\frac{c\log x}{\mathcal L_U}\right).
\label{eq:vertical-log-bound}
\end{align}

Putting together \eqref{eq:perron-log-convolution}, \eqref{eq:contour-shift-log}, \eqref{eq:horizontal-log-bound}, and \eqref{eq:vertical-log-bound}, we choose $U=\exp(\sqrt{\log x})$. Recall that $\mathcal L_U=\log\bigl(R_0(U+3)\bigr)\asymp\sqrt{\log x}$ with fixed comparison constants. Consequently, for some sufficiently small $c>0$,
\[
\frac{\mathcal L_U^4}{U} +\mathcal L_U^5 \exp\left(-\frac{c\log x}{\mathcal L_U}\right)\ll_A \exp(-c\sqrt{\log x}).
\]
Moreover, after decreasing $c$ if necessary, the Perron
truncation error satisfies
\[
\frac{x(\log x)^3}{\sqrt U} \ll x\exp(-c\sqrt{\log x}).
\]
Thus the total contribution of the three shifted integrals and the Perron truncation error is
\begin{align}
O_A\left(\mathcal K(h,k)x\exp(-c\sqrt{\log x})\right).
\label{eq:shifted-integrals-error}
\end{align}
uniformly in $q,\chi,g,\psi,h,k$ and $R_0$ under the stated conditions.

\smallskip
\item \textbf{Case II: Fixed zero-free half-plane.} Here $\sigma_0(U)=1-\delta_0$, where $0<\delta_0<\delta$ and $0<\delta\le 1/2$. We assume $q\le x^A$ for some fixed $A>0$ and $Q\le x$, and recall that $T_g=qg(U+3)$. By the estimates established above, for every $\varepsilon>0$,
\begin{align}
|A(z)|\ll_{\delta,\delta_0,\varepsilon} \mathcal{K}(h,k)T_g^\varepsilon\log T_g,
\label{eq:A-QRH-uniform-bound}
\end{align}
uniformly on the shifted vertical segment and the two horizontal segments.

Arguing as in Case~I, the horizontal integrals satisfy
\begin{align}
\int_{1-\delta_0}^\omega |A(\sigma\pm iU)|\frac{x^\sigma}{|\sigma\pm iU|}\,d\sigma &\ll_{\delta,\delta_0,\varepsilon} \mathcal{K}(h,k)\frac{xT_g^\varepsilon\log T_g}{U},
\label{eq:horizontal-QRH-bound}
\end{align}
while the vertical integral satisfies
\begin{align}
\left|\int_{1-\delta_0-iU}^{1-\delta_0+iU} A(z)x^z\frac{dz}{z}\right| &\ll_{\delta,\delta_0,\varepsilon} \mathcal K(h,k)x^{1-\delta_0} T_g^\varepsilon\log T_g\log(U+3).
\label{eq:vertical-QRH-bound}
\end{align}

Take $0<\eta<\delta$, set $\delta_0=\delta-\eta/2$, and choose $U=x^{2\delta}$. Since $T_g\ll x^{A+1+2\delta}$, we can take $\varepsilon>0$ small enough that $T_g^\varepsilon(\log x)^2\ll_{A,\delta,\eta}x^{\eta/2}$. With this choice, the horizontal and vertical bounds \eqref{eq:horizontal-QRH-bound} and \eqref{eq:vertical-QRH-bound} each contribute $O_{A,\delta,\eta}(\mathcal K(h,k)x^{1-\delta+\eta})$. On the other hand, the Perron truncation error in \eqref{eq:perron-log-convolution} is $O(x^{1-\delta}(\log x)^3)$, which can be absorbed by the same bound. Therefore, the total error is
\begin{equation}\label{eq:shifted-integrals-QRH-error}
O_{A,\delta,\eta}\bigl(\mathcal K(h,k)x^{1-\delta+\eta}\bigr).
\end{equation}
uniformly for $q\le x^A$ and $g\le Q\le x$.
\end{enumerate}

\noindent
Combining the estimates in both cases with
\eqref{eq:contour-shift-log}, we obtain
\begin{align}
\sum_{\substack{u\le x\\(u,k)=1}} (\Lambda\chi*(\chi\log))(hu)\psi(u) &=\operatorname*{Res}_{z=1}\left(A(z)\frac{x^z}{z}\right)
+\begin{cases}
O_A\left( \mathcal K(h,k)x\exp(-c\sqrt{\log x})\right), &\text{Case I},\\[2mm]
O_{A,\delta,\eta}\left(\mathcal K(h,k)x^{1-\delta+\eta} \right), &\text{Case II}.
\end{cases}
\label{eq:sum-log-residue}
\end{align}

\subsubsection{Computation of the residue at $z=1$}

We now evaluate
\[
\operatorname*{Res}_{z=1}\left(A(z)\frac{x^z}{z}\right).
\]
If $\chi\psi$ is nonprincipal, then $L(z,\chi\psi)$ is holomorphic and nonzero at $z=1$. Since the finite Euler factors and all the functions $\eta$ appearing in $A(z)$ are also holomorphic there, the residue vanishes. Henceforth, assume that $\chi\psi$ is principal, which, by the primitivity of $\chi$ and $\psi$, implies $\psi=\overline{\chi}$ and $g=q$.

Put
\[
P(z)=L(z,\chi\psi)\Phi(z;k,\chi\psi).
\]
Since $\eta(z;k,\psi)=\Phi'(z;k,\chi\psi)/\Phi(z;k,\chi\psi)$, logarithmic differentiation gives
\[
G(z;\psi)-\eta(z;k,\psi)=-\frac{P'(z)}{P(z)}.
\]
Consequently,
\[
B_1(z)=\chi(h)\left(\frac{P'(z)^2}{P(z)}-(\log h)P'(z)\right).
\]
For $p\nmid k$, we have
\[
\Phi(z;p^\ell k,\chi\psi)=\Phi(z;k,\chi\psi)(1-\chi(p)\psi(p)p^{-z}),
\qquad
\eta(z;p,\ell,\psi)=\frac{\log p}{1-\chi(p)\psi(p)p^{-z}}.
\]
Expanding the derivative in $B_2$, we obtain
\begin{align}
B_2(z)=\chi(h)\sum_{\substack{p^\ell\mid h,\,p\nmid k}}(\log p)
\left[\log\left(\frac{h}{p^\ell}\right)P(z)-P'(z)
-\frac{\chi(p)\psi(p)p^{-z}\log p}{1-\chi(p)\psi(p)p^{-z}}P(z)\right].
\end{align}
Similarly, since $\Phi(z;p^\ell k,\chi\psi)=\Phi(z;k,\chi\psi)$ whenever $p\mid k$, we have
\[
B_3(z)=\chi(h)\sum_{\substack{p^\ell\mid h,\,p\mid k}}(\log p)
\left[\log\left(\frac{h}{p^\ell}\right)P(z)-P'(z)\right].
\]

Define
\[
C_h=\sum_{p^\ell\mid h}(\log p)\log\left(\frac{h}{p^\ell}\right),
\qquad
D_{h,k}(z)=\sum_{\substack{p^\ell\mid h,\,p\nmid k}}
\frac{\chi(p)\psi(p)p^{-z}(\log p)^2}{1-\chi(p)\psi(p)p^{-z}}.
\]
Here and below, the sum over $p^\ell\mid h$ runs over all prime powers dividing $h$, with $1\le\ell\le v_p(h)$.

Since $\sum_{p^\ell\mid h}\log p=\log h$, combining the three terms yields
\begin{align}
A(z)=\chi(h)\left[\frac{P'(z)^2}{P(z)}
-2(\log h)P'(z)+\bigl(C_h-D_{h,k}(z)\bigr)P(z)\right].
\label{eq:A-residue-simplified}
\end{align}

To compute the residue, write $t=z-1$ and
\[
P(z)=\frac{a}{t}+b+ct+O(t^2).
\]
Then
\[
\frac{P'(z)^2}{P(z)}
=\frac{a}{t^3}-\frac{b}{t^2}+\frac{b^2/a-3c}{t}+O(1),
\qquad
P'(z)=-\frac{a}{t^2}+c+O(t).
\]
Since $D_{h,k}(z)$ is holomorphic at $z=1$ and $\psi=\overline{\chi}$, its value $D_{h,k}(1)$ is the coefficient $D_{h,qk}$ defined in Lemma~\ref{lem:6.8}, namely,
\[
D_{h,qk}=D_{h,k}(1)
=\sum_{\substack{p^v\parallel h,\, p\nmid qk}}\frac{v(\log p)^2}{p-1}.
\]
Thus, we have
\[
A(z)=\chi(h)\left[
\frac{a}{t^3}+\frac{2a\log h-b}{t^2}
+\frac{b^2/a-3c+a(C_h-D_{h,qk})}{t}+O(1)
\right].
\]
On the other hand, with $Y=\log x-1$, we have
\[
\frac{x^z}{z}=x\left(1+Yt+\frac{Y^2+1}{2}t^2+O(t^3)\right).
\]
Therefore,
\begin{align}
\operatorname*{Res}_{z=1}\left(A(z)\frac{x^z}{z}\right)
=\chi(h)x\left[\frac{a}{2}(Y^2+1)+(2a\log h-b)Y
+\frac{b^2}{a}-3c+a(C_h-D_{h,qk})\right].
\label{eq:res-A-final}
\end{align}

It remains to determine the coefficients $a,b,c$. Since $\chi\psi$ is principal and $g=q$, we may write
\[
P(z)=\zeta(z)F(z),\qquad
F(z)=\prod_{p\mid qk}(1-p^{-z}).
\]
Recalling the definitions of $W_0,W_1,W_2$ in Lemma \ref{lem:6.8}, logarithmic differentiation gives
\begin{align}
F(1)&=W_0(qk),\\
F'(1)&=W_0(qk)W_1(qk),\\
F''(1)&=W_0(qk)\bigl(W_1(qk)^2-W_2(qk)\bigr).
\end{align}
Using the Laurent expansion
\[
\zeta(1+t)=\frac1t+\gamma_E-\gamma_1t+O(t^2),
\]
where $\gamma_E$ and $\gamma_1$ denote Euler's constant and the first Stieltjes constant, respectively, we obtain
\begin{align}
a&=W_0(qk),\notag\\
b&=W_0(qk)\bigl(\gamma_E+W_1(qk)\bigr),\notag\\
c&=W_0(qk)\left(-\gamma_1+\gamma_E W_1(qk)
+\frac{W_1(qk)^2-W_2(qk)}{2}\right).
\label{eq:residue-abc}
\end{align}
Moreover,
\[
C_h=(\log h)^2-\frac12\sum_{p^v\parallel h}v(v+1)(\log p)^2.
\]
Substituting these expressions into \eqref{eq:res-A-final} and collecting powers of $\log x$, we conclude that
\begin{align}
\operatorname*{Res}_{z=1}\left(A(z)\frac{x^z}{z}\right)
&=\chi(h)xW_0(qk)\left[\frac12(\log x)^2+C_1(h,qk)\log x+C_0(h,qk)\right],
\label{eq:res-A-explicit}
\end{align}
where $C_1(h,qk)$ and $C_0(h,qk)$ are as defined in Lemma \ref{lem:6.8}.
This agrees with the main term in Lemma \ref{lem:6.8} and completes the residue computation.

\subsection{Proof of Theorem~\ref{thm:6.4}}

Suppose that $x_n$ and $y_n$ are multiplicative and supported on squarefree integers coprime to $q$. In Case~I, fix $A>0$ and assume that $q\le(\log T)^A$ and $M\le\exp(a\sqrt{\log T})$, where $0<a\le1$ will be chosen sufficiently small in terms of $A$. Set $Q=qM$ and $R_0=\exp(2\sqrt{\log T})$, so that $qQ\le R_0$ for sufficiently large $T$. With $B=B(q,R_0)$ chosen as in the theorem, we have $(q,B)=1$. The support condition then gives $(qk,B)=1$ for every supported index $k$. Thus every auxiliary character of conductor $g\mid qk$ satisfies $(g,B)=1$, as required in Case~I of Lemma~\ref{lem:6.8}. The coprimality of the support with $q$ also simplifies the evaluation of $\mathcal M_{\overline{\chi}}$.

In Case~II, we use the fixed zero-free half-plane and the corresponding restrictions on $q$ and $M$ from Theorem~\ref{thm:6.4}.

\subsubsection{Error term \texorpdfstring{$\mathcal{E}$}{E} evaluation}

To evaluate $\mathcal{E}$ in \eqref{def:E}, we change the order of summation and expand the definition of $a(m)$ to obtain
\begin{align}
\mathcal{E} &= \frac{\tau(\overline{\chi})}{q} \sum_{k \le M} \frac{\overline{x_k}}{k} \sum_{\ell \mid q} \sum_{g \mid k} \sideset{}{^*}\sum_{\substack{\psi\,(\mathrm{mod}\,g\ell)\\ \psi \ne \overline{\chi}}} \tau(\overline{\psi}) \sum_{d \mid kq} \delta(g\ell,kq,d,\psi)  \sum_{\frac{kqT}{2\pi d}<m\le\frac{kqT}{\pi d}} a(md)\psi(m) \label{eq:E-1}\\
&= \frac{\tau(\overline{\chi})}{q} \sum_{k \le M} \frac{\overline{x_k}}{k} \sum_{\ell \mid q} \sum_{g \mid k} \sideset{}{^*}\sum_{\substack{\psi\,(\mathrm{mod}\,g\ell)\\ \psi \ne \overline{\chi}}} \tau(\overline{\psi}) \sum_{d \mid kq} \delta(g\ell,kq,d,\psi) \nonumber\\
&\quad \times \sum_{sh=d} \sum_{\substack{sv\le M\\(v,h)=1}} \overline{y_{sv}}\psi(v) \sum_{\frac{kqT}{2\pi dv}<u\le\frac{kqT}{\pi dv}} (\Lambda\chi*(\chi\log))(hu)\psi(u). \label{eq:E-2}
\end{align}
To verify the second equality, fix $d$ and write
\[
a(dm)=\sum_{\substack{w\le M\\w\mid dm}}
\overline{y_w}\,(\Lambda\chi*(\chi\log))(dm/w).
\]
For each $w$ in this sum, put $s=(d,w)$, $h=d/s$, and $v=w/s$. Then $(h,v)=1$, so $w\mid dm$ is equivalent to $v\mid hm$, and hence to $v\mid m$. Writing $m=uv$, we have $dm/w=hu$ and $\psi(m)=\psi(u)\psi(v)$. Conversely, given $sh=d$, $sv\le M$, $(h,v)=1$, and $v\mid m$, the choice $w=sv$ recovers $s=(d,w)$. Thus the change of variables is bijective. The bounds on $m$ become
\[
\frac{kqT}{2\pi dv}<u\le\frac{kqT}{\pi dv},
\]
which gives \eqref{eq:E-2}.

Before we apply Lemma \ref{lem:6.8}, we recall Lemma~6.12 of \cite{Junxian}.

\begin{lem}[Lemma 6.12 of \cite{Junxian}]
\label{lem:delta-bound}
Let $k,q\ge1$ with $(k,q)=1$, and let $g\mid k$ and $\ell\mid q$. If $\psi$ is a primitive Dirichlet character modulo $g\ell$, then, for every $d\ge1$,
\[
|\delta(g\ell,kq,d,\psi)|
\ll\frac{(d,kq/(g\ell))}{\varphi(kq)},
\]
with an absolute implied constant.
\end{lem}

We apply Lemma~\ref{lem:6.8} at $x=kqT/(\pi dv)$ and $x=kqT/(2\pi dv)$. Since $d\mid kq$ and $v\le M$, both endpoints satisfy
\[
\frac{T}{2\pi M}\le x\le\frac{qMT}{\pi}.
\]
Also, $h\le d\le qM$ and $g\ell\le qM$, so we take $Q=qM$.

In Case~I, $(q,B)=1$ by the choice of $B=B(q,R_0)$, and $(k,B)=1$ by the support condition. Since $g\ell\mid qk$, it follows that $(g\ell,B)=1$. We use the same cutoff $R_0=\exp(2\sqrt{\log T})$ and the same prime $B$ at both endpoints. The bounds on $q$ and $M$ give
\[
\log x=\log T+O_A(\sqrt{\log T}),\qquad \log(qQ)\le a\sqrt{\log T}+2A\log\log T.
\]
Since $a\le 1$, for sufficiently large $T$ we have
\[
h\le Q\le x,\qquad q\le(\log x)^{A+1},\qquad Q\le\exp(2\sqrt{\log x}),\qquad qQ\le R_0,\qquad \log R_0\asymp\sqrt{\log x}.
\]
Thus Case~I of Lemma~\ref{lem:6.8} applies with $A+1$ in place of $A$.

In Case~II, the hypotheses of Theorem~\ref{thm:6.4} give $h\le Q\le T/(2\pi M)\le x$ and $q\le (T/(2\pi M))^A\le x^A$ at both endpoints. Thus Case~II of Lemma~\ref{lem:6.8} applies as well.

Since $\psi\ne\overline{\chi}$, the residue term vanishes at both endpoints. Subtracting the two estimates gives
\begin{align}
\sum_{\frac{kqT}{2\pi dv}<u\le\frac{kqT}{\pi dv}}(\Lambda\chi*(\chi\log))(hu)\psi(u) \ll \mathcal K(h,1)\mathscr R(T)\frac{kqT}{\pi dv},
\label{eq:E-inner-bound}
\end{align}
where
\[
\mathscr R(T)= \begin{cases} \exp(-c\sqrt{\log T}), & \text{Case I},\\
T^{-\delta+\varepsilon}M^{\delta-\varepsilon}, & \text{Case II},
\end{cases}
\]
for some sufficiently small $c=c(A)>0$ and, in Case~II, $0<\varepsilon<\delta$. The implied constant depends at most on $A$ in Case~I and on $A,\delta,\varepsilon$ in Case~II. The Case~I threshold is ineffective and is uniform in $q$ and $\chi$.

Substituting \eqref{eq:E-inner-bound} into \eqref{eq:E-2} and using $|\tau(\overline{\chi})|=\sqrt q$, we obtain
\begin{align}
\mathcal E
&\ll \sqrt q\,T\mathscr R(T)\sum_{k\le M}|x_k|\sum_{\ell\mid q}\sum_{g\mid k}\sum_{\psi\,(\mathrm{mod}\,g\ell)}^*|\tau(\overline{\psi})|\sum_{d\mid kq}\frac{|\delta(g\ell,kq,d,\psi)|}{d}\sum_{sh=d}\mathcal K(h,1)\sum_{\substack{sv\le M\\(v,h)=1}}\frac{|y_{sv}|}{v}.
\label{eq:E-bound-1}
\end{align}
By multiplicativity of $y_n$ and its squarefree support, we have $|y_{sv}|\le |y_s||y_v|$. Since $h\mid d\mid kq$, it follows that
\[
\sum_{sh=d}\mathcal K(h,1)\sum_{\substack{sv\le M\\(v,h)=1}}\frac{|y_{sv}|}{v}
\ll (1+\log(qM))^4j(d)(\tau*|y|)(d)\left\lVert\frac{y_n}{n}\right\rVert_1.
\]
Moreover, by Lemma~\ref{lem:delta-bound}, the identity $|\tau(\overline{\psi})|=\sqrt{g\ell}$, and the fact that there are at most $\phi(g\ell)$ primitive characters modulo $g\ell$, we have
\[
\sum_{\psi\,(\mathrm{mod}\,g\ell)}^* |\tau(\overline{\psi})\delta(g\ell,kq,d,\psi)| \ll \frac{\sqrt{g\ell}\,\phi(g\ell)}{\phi(kq)} \left(d,\frac{kq}{g\ell}\right).
\]
Consequently,
\begin{align}
|\mathcal E| &\ll \sqrt q\,T\mathscr R(T)(1+\log(qM))^4 \left\lVert\frac{y_n}{n}\right\rVert_1 \sum_{k\le M}|x_k| \sum_{\ell\mid q}\sum_{g\mid k} \sqrt{g\ell}\,\phi(g\ell)\notag\\
&\quad\times \sum_{d\mid kq} \frac{(d,kq/(g\ell))}{\varphi(kq)} \frac{(\tau*|y|)(d)j(d)}{d}.
\label{eq:E-bound-2}
\end{align}

Since $(k,q)=1$, every divisor $d\mid kq$ can be written uniquely as $d=ab$, where $a\mid k$ and $b\mid q$. By multiplicativity, we have
\begin{align}
&\sum_{d\mid kq}\frac{(d,kq/(g\ell))}{d}(\tau*|y|)(d)j(d)\notag\\
&\quad=\sum_{a\mid k}\frac{(a,k/g)(\tau*|y|)(a)j(a)}{a}
\sum_{b\mid q}\frac{(b,q/\ell)(\tau*|y|)(b)j(b)}{b}\notag\\
&\quad\ll_\varepsilon q^\varepsilon j(k)(\tau_3*|y|)(k),
\label{eq:E-divisor-bound}
\end{align}
where $\tau_3=1*\tau$. In the last step, we use the fact that $(\tau*|y|)(b)=\tau(b)$ for $b\mid q$, so the second sum is $O_\varepsilon(q^\varepsilon)$, while the first is bounded by $j(k)(1*\tau*|y|)(k)$.

Substituting \eqref{eq:E-divisor-bound} into \eqref{eq:E-bound-2}, we use $(k,q)=1$ to write
\[
\sum_{\ell\mid q}\sum_{g\mid k}\sqrt{g\ell}\,\phi(g\ell)\le \sum_{r\mid kq}r^{3/2}\le \zeta(3/2)(kq)^{3/2}.
\]
Using $\phi(kq)^{-1}\ll_\varepsilon(kq)^{-1+\varepsilon}$, we obtain
\begin{equation}\label{eq:E-bound-3}
|\mathcal E|\ll q^{1+\varepsilon}M^\varepsilon T\mathscr R(T)\left\lVert\frac{y_n}{n}\right\rVert_1 \sum_{k\le M}|x_k|k^{1/2+\varepsilon}j(k)(\tau_3*|y|)(k).
\end{equation}
Since $(\tau_3*|y|)(k)\le\lVert y_n\rVert_\infty\tau_4(k)$ and $j(k)\tau_4(k)\ll_\varepsilon k^\varepsilon$, we conclude, after starting with a smaller auxiliary exponent, that
\begin{equation}\label{eq:E-common-final}
|\mathcal E|\ll q^{1+\varepsilon}M^{1/2+\varepsilon}T\mathscr R(T)\lVert x_n\rVert_1\lVert y_n\rVert_\infty\left\lVert\frac{y_n}{n}\right\rVert_1.
\end{equation}
The implied constants also inherit the parameter dependence in \eqref{eq:E-inner-bound}.

In Case~I, taking $M\le\exp(a\sqrt{\log T})$ with $a=a(A)>0$ sufficiently small allows us to absorb $M^{1/2+\varepsilon}$ into the exponential saving in $\mathscr R(T)$. Thus, for some $c=c(A)>0$,
\begin{equation}\label{eq:E-final-classical}
|\mathcal E|\ll_{A,\varepsilon}q^{1+\varepsilon}T e^{-c\sqrt{\log T}}\lVert x_n\rVert_1\lVert y_n\rVert_\infty\left\lVert\frac{y_n}{n}\right\rVert_1.
\end{equation}
The auxiliary exponent in \eqref{eq:E-common-final} may be taken at most $\min(\varepsilon,1/2)$, so the choice of $a$ is independent of $\varepsilon$. In Case~II, substituting the corresponding value of $\mathscr R(T)$ and adjusting the auxiliary exponent gives
\begin{equation}\label{eq:E-final-QRH}
|\mathcal E|\ll_{A,\delta,\varepsilon}q^{1+\varepsilon}T^{1-\delta+\varepsilon}M^{1/2+\delta+\varepsilon}\lVert x_n\rVert_1\lVert y_n\rVert_\infty\left\lVert\frac{y_n}{n}\right\rVert_1.
\end{equation}

\subsubsection{Evaluation of the main term \texorpdfstring{$\mathcal M_{\overline{\chi}}$}{M-chi}}

Recall that
\[
\mathcal M_{\overline{\chi}}
=\frac{\tau(\overline{\chi})}{q}\sum_{k\le M}\frac{\overline{x_k}}{k}
\sum_{\substack{kqT/(2\pi)<m\le kqT/\pi\\q\mid k'}}
a(m)\frac{\tau(\chi)\mu(k'/q)\chi(k'/q)\overline{\chi}(-m')}{\phi(k')},
\]
where
\[
k'=\frac{kq}{(m,kq)},\qquad m'=\frac{m}{(m,kq)}.
\]
Since $x_k$ is supported on integers coprime to $q$, we have $(k,q)=1$, and hence $(m,kq)=(m,k)(m,q)$. It follows that $q\mid k'$ if and only if $(m,q)=1$, in which case
\[
k'=\frac{qk}{(m,k)}, \qquad m'=\frac{m}{(m,k)}.
\]

Write $l=(m,k)$, $k=lk_1$, and $m=lm_1$, so that $(m_1,k_1)=1$, and relabel $k_1,m_1$ as $k,m$. Using $\tau(\chi)\tau(\overline{\chi})\chi(-1)=q$ and $\phi(qk)=\phi(q)\phi(k)$, we obtain
\begin{align}
\mathcal M_{\overline{\chi}} &=\frac{1}{\phi(q)}\sum_{k\le M}\frac{\overline{x_k}}{k}\sum_{\substack{kqT/(2\pi)<m\le kqT/\pi\\(m,q)=1}} a(m)\frac{\mu(k/(m,k))\chi(k/(m,k))\overline{\chi}(m/(m,k))}{\phi(k/(m,k))}\notag\\
&=\frac{1}{\phi(q)}\sum_{lk\le M}\frac{\overline{x}_{lk}\mu(k)\chi(k)}{lk\phi(k)} \sum_{\substack{kqT/(2\pi)<m\le kqT/\pi\\(m,kq)=1}} a(lm)\overline{\chi}(m) \notag\\
&=\frac{1}{\phi(q)}\sum_{lk\le M}\frac{\overline{x}_{lk}\mu(k)\chi(k)}{lk\phi(k)} \sum_{sh=l}\sum_{\substack{sv\le M\\(v,hkq)=1}}\overline{y}_{sv}\overline{\chi}(v) \sum_{\substack{kqT/(2\pi)<uv\le kqT/\pi\\(u,kq)=1}}(\Lambda\chi*(\chi\log))(hu)\overline{\chi}(u).
\label{eq:M-chi-final}
\end{align}
The last equality follows by expanding $a(lm)$ as before and writing $m=uv$.

Since $\overline{\chi}(u)=0$ when $(u,q)>1$, we may replace $(u,kq)=1$ by $(u,k)=1$ in the inner sum. Put
\[
 P_{h,qk}(t)=\frac12t^2+C_1(h,qk)t+C_0(h,qk).
\]
We apply Lemma~\ref{lem:6.8} in $x= {kqT}/{(\pi v)}$ and $x = {kqT}/{(2\pi v)}$ with $\psi=\overline{\chi}$ and the coprimality parameter $k$. Here $(h,q)=1$, and $\psi$ has conductor $q\le Q=qM$. Again, at either endpoint, we have $x \ge qT/(2\pi M)$. In Case~I, $\log x\asymp\log T$ uniformly, so the size conditions of Lemma~\ref{lem:6.8} hold with $A+1$ in place of $A$. We use the same cutoff $R_0$ and prime $B$ as before, and the coprimality condition holds because $(q,B)=1$. In Case~II, the hypotheses of Theorem~\ref{thm:6.4} give $h\le Q\le T/(2\pi M)\le x$ and $q\le x^A$.

By subtracting the two formulas from Lemma~\ref{lem:6.8}, the innermost sum of \eqref{eq:M-chi-final} equals
\begin{equation}\label{eq:M-chi-lemma}
\frac{\chi(h)kqT}{2\pi v}W_0(qk)\widetilde P_{h,qk}\Big(\log \frac{kqT}{\pi v}\Big) +\mathcal E\Big(\frac{kqT}{\pi v},h,k,\overline{\chi}\Big)-\mathcal E\Big(\frac{kqT}{2\pi v},h,k,\overline{\chi}\Big),
\end{equation}
where
\begin{equation}\label{eq:M-chi-poly}
\begin{aligned}
\widetilde P_{h,qk}(t) &=2P_{h,qk}(t)-P_{h,qk}(t-\log 2)\\ &=\frac12t^2+(\log 2+C_1(h,qk))t+C_0(h,qk)+(\log 2)C_1(h,qk)-\frac{(\log 2)^2}{2}.
\end{aligned}
\end{equation}
Since $W_0(qk)=\phi(q)\phi(k)/(qk)$, substituting \eqref{eq:M-chi-lemma} into \eqref{eq:M-chi-final} gives
\begin{equation}\label{eq:M-chi-main}
\mathcal M_{\overline{\chi}} =\frac{T}{2\pi}\sum_{lk\le M}\frac{\overline{x}_{lk}\mu(k)\chi(k)}{lk} \sum_{sh=l}\chi(h)\sum_{\substack{sv\le M\\(v,hkq)=1}} \frac{\overline{y}_{sv}\overline{\chi}(v)}{v} \widetilde P_{h,qk}\left(\log\frac{kqT}{\pi v}\right) +\mathcal E_{\overline{\chi}}.
\end{equation}

In Case~I, since $\log(kqT/(2\pi v))\asymp\log T$ uniformly, the error in \eqref{eq:M-chi-lemma} is
\[
O_A\left(\mathcal K(h,k)\exp(-c\sqrt{\log T}) \frac{kqT}{\pi v} \right).
\]
Thus
\begin{equation}\label{eq:M-chi-error}
|\mathcal E_{\overline{\chi}}|
\ll_A \frac{qT}{\phi(q)}e^{-c\sqrt{\log T}} \sum_{lk\le M}\frac{|x_{lk}|}{l\phi(k)}\sum_{sh=l}\mathcal K(h,k) \sum_{\substack{sv\le M\\(v,hkq)=1}}\frac{|y_{sv}|}{v}.
\end{equation}
By multiplicativity and squarefree support, $|y_{sv}|\le |y_s||y_v|$. Moreover, for every $\nu>0$, the standard divisor bounds give
\[
\frac{k}{\phi(k)}\sum_{sh=l}\mathcal K(h,k)|y_s| \ll_\nu (lk)^\nu\lVert y_n\rVert_\infty.
\]
The resulting factor $M^\nu$ is absorbed into the exponential saving by taking $a$ sufficiently small with $\nu$ fixed. Thus, for some $c=c(A)>0$,
\begin{equation}\label{eq:M-chi-error-final}
|\mathcal E_{\overline{\chi}}| \ll_{A,\varepsilon}\frac{q^{1+\varepsilon}}{\phi(q)}T e^{-c\sqrt{\log T}} \left\lVert\frac{x_n}{n}\right\rVert_1\lVert y_n\rVert_\infty \left\lVert\frac{y_n}{n}\right\rVert_1.
\end{equation}

In Case~II, Lemma~\ref{lem:6.8} gives
\begin{equation}\label{eq:M-chi-error-QRH}
|\mathcal E_{\overline{\chi}}| \ll_{A,\delta,\varepsilon}\frac{(qT)^{1-\delta+\varepsilon}}{\phi(q)} \sum_{lk\le M}\frac{|x_{lk}|k^{1-\delta+\varepsilon}}{lk\phi(k)}\sum_{sh=l}\mathcal K(h,k)\sum_{\substack{sv\le M\\(v,hkq)=1}} \frac{|y_{sv}|}{v^{1-\delta+\varepsilon}}.
\end{equation}
For $0<\varepsilon<\delta$, we have $k^{1-\delta+\varepsilon}/\phi(k)\le k/\phi(k)$ and
\[
\left\lVert\frac{y_n}{n^{1-\delta+\varepsilon}}\right\rVert_1 \le M^{\delta-\varepsilon}\left\lVert\frac{y_n}{n}\right\rVert_1.
\]
Using the same divisor bounds with $\nu=\varepsilon$, we obtain
\begin{equation}\label{eq:M-chi-error-ZFR}
|\mathcal E_{\overline{\chi}}| \ll_{A,\delta,\varepsilon}\frac{(qT)^{1-\delta+\varepsilon}}{\phi(q)}M^{\delta+\varepsilon} \left\lVert\frac{x_n}{n}\right\rVert_1\lVert y_n\rVert_\infty \left\lVert\frac{y_n}{n}\right\rVert_1.
\end{equation}

Writing $l=sh$ and $u=hk$ in \eqref{eq:M-chi-main}, and using $\chi(h)\chi(k)=\chi(u)$, we obtain
\begin{equation}\label{eq:M-chi-rearranged}
\mathcal M_{\overline{\chi}} =\frac{T}{2\pi}\sum_{su\le M}\frac{\overline{x}_{su}\chi(u)}{su} \sum_{\substack{sv\le M\\(v,uq)=1}}\frac{\overline{y}_{sv}\overline{\chi}(v)}{v} \sum_{hk=u}\mu(k)\widetilde P_{h,qk}\left(\log\frac{kqT}{\pi v}\right) +\mathcal E_{\overline{\chi}}.
\end{equation}
With $L_v=\log(qT/(\pi v))$, expanding the quadratic polynomial gives
\begin{equation}\label{eq:M-chi-mobius}
\sum_{hk=u}\mu(k)\widetilde P_{h,qk}(L_v+\log k) =\frac12\delta(u)L_v^2+\mathcal A(u)L_v+\mathcal B(u),
\end{equation}
where $\delta(u)=1$ if $u=1$ and $0$ otherwise, and
\begin{align}
\mathcal A(u) &=\sum_{hk=u}\mu(k)\bigl(\log k+\log 2+C_1(h,qk)\bigr),
\label{eq:M-chi-A}\\
\mathcal B(u)
&=\sum_{hk=u}\mu(k)\bigg[\frac12(\log k)^2+(\log 2+C_1(h,qk))\log k +C_0(h,qk)+(\log 2)C_1(h,qk)-\frac{(\log 2)^2}{2}\bigg].
\label{eq:M-chi-B}
\end{align}

For each contributing $u$, we have $(u,q)=1$. Thus $W_1(qk)=W_1(q)+W_1(k)$ for every $k\mid u$. Substituting $C_1(h,qk)=2\log h-1-\gamma_E-W_1(q)-W_1(k)$ and using $\sum_{k\mid u}\mu(k)=\delta(u)$ and $\sum_{k\mid u}\mu(k)\log k=-\Lambda(u)$, we obtain
\[
\mathcal A(u)=\bigl(\log 2-1-\gamma_E-W_1(q)\bigr)\delta(u) +\Lambda(u)+\sum_{p^r=u}\frac{\log p}{p-1},
\]
where the last sum is zero unless $u$ is a positive power of a prime. Consequently,
\begin{equation}\label{eq:M-chi-final-main}
\mathcal M_{\overline{\chi}} =\frac{T}{2\pi}\sum_{su\le M}\frac{\overline{x}_{su}\chi(u)}{su} \sum_{\substack{sv\le M\\(v,uq)=1}}\frac{\overline{y}_{sv}\overline{\chi}(v)}{v} \left[\frac12\delta(u)L_v^2+\mathcal A(u)L_v+\mathcal B(u)\right] +\mathcal E_{\overline{\chi}}.
\end{equation}
This completes the proof of Theorem~\ref{thm:6.4}.

Combining the three contour integrals gives the following formula for $S(T_1, T_2)$ under either zero-free-region hypothesis.

\begin{thm}
\label{thm:6.1}
Assume all the hypotheses and recall all the notations of Theorem~\ref{thm:6.4}.
Let $P_1$ and $P_2$ be the polynomials in Lemma~\ref{lem:right-integral}. For every $\varepsilon>0$, with $\varepsilon<\delta$ in Case~II, and all sufficiently large $T$, we have
\begin{multline}
S(T_1, T_2) =\frac{T}{2\pi}\sum_{nu\le M}\frac{\chi(n)x_u y_{nu}}{nu}\left[ P_2\left(\log\frac{qT}{2\pi}\right) -2\log n\,P_1\left(\log\frac{qT}{2\pi}\right) +\sum_{mk=n}\Lambda(m)\log k \right] \\
-\frac{T}{2\pi} \sum_{su\le M}\frac{x_{su}\overline{\chi}(u)}{su} \sum_{\substack{sv\le M\\(v,uq)=1}}\frac{y_{sv}\chi(v)}{v}\left[\frac12\delta(u)L_v^2+\mathcal A(u)L_v+\mathcal B(u)\right]\\
+O_\varepsilon\Bigg(M(qT)^{1/2+\varepsilon}\left\lVert\frac{x_n}{n}\right\rVert_1\left\lVert\frac{y_n}{n}\right\rVert_1+\mathcal L^4T^\varepsilon
\left[\lVert x_n\rVert_\infty\left\lVert\frac{y_n}{n}\right\rVert_1+\left\lVert\frac{x_n}{n}\right\rVert_1\left(M\lVert y_n\rVert_\infty+\lVert y_n\rVert_1\right)\right]\\
+q^{1/2}T^{1/2}\lVert x_n\rVert_1\left[\mathcal L^3\left\lVert\frac{y_n}{n}\right\rVert_1+\mathcal L\log^4(qMT)\lVert y_n\rVert_\infty\right]
+|\mathcal E|+|\mathcal E_{\overline{\chi}}|\Bigg).
\label{eq:theorem-6.1-main}
\end{multline}

\end{thm}

\begin{proof}
Insert the evaluations from Lemma~\ref{lem:right-integral} and Theorem~\ref{thm:6.4}, together with the bound for $S_H$, into $S=S_R-S_L+S_H$. Since $S_L=\overline{I_L}$ and the quadratic expression  $\frac12\delta(u)L_v^2+\mathcal A(u)L_v+\mathcal B(u)$ is real, conjugating the main term of $I_L$ gives the second sum in \eqref{eq:theorem-6.1-main}, with the minus sign from the contour decomposition. The error terms contribute their absolute values.
\end{proof}

\section{Resonator Coefficients}
\label{sec:resonator}

We use the same character-twisted resonator in both cases of Theorem~\ref{thm:6.4}. The construction follows \cite[Section~7]{Junxian}, with the twists replacing the restriction $p\equiv1\pmod q$.

Let $\chi$ be a primitive Dirichlet character of conductor $q\ge 1$, and put
\[
K^2=\log M\log_2 M,\qquad \log_2 M=\log\log M.
\]
In Case~I, let $B=B(q,R_0)$ be as in Theorem~\ref{thm:6.4}. In Case~II, set $B=1$. Define a nonnegative multiplicative function $f$, supported on squarefree integers, by
\[
f(p)=
\begin{cases}
\displaystyle\frac{K}{\log p}, & K^2\le p\le\exp((\log K)^2),\quad (p,qB)=1,\\
0, & \text{otherwise}.
\end{cases}
\]
In both cases, we take the character-twisted coefficients
(cf.~\cite[Section~2]{A-P})
\[
x_n=\chi(n)f(n),\qquad y_n=\overline{\chi(n)}f(n).
\]
Since $y_n=\overline{x_n}$, RH for $L(s,\chi)$ gives $Y(1-\rho)=\overline{X(\rho)}$ at each nontrivial zero $\rho$ of $L(s,\chi)$. Thus $X(\rho)Y(1-\rho)=|X(\rho)|^2\ge0$. The character factors in the two main terms of Theorem~\ref{thm:6.1} also cancel:
\[
\chi(n)x_u y_{nu}=f(u)f(nu),\qquad x_{su}\overline{\chi(u)}y_{sv}\chi(v)=f(su)f(sv).
\]
Here we used that every integer in the support of $f$ is coprime to $q$.

\begin{lem}
\label{lem:resonator-norms}
As $M\to\infty$, the following estimates hold uniformly in $q$, $\chi$, and $B$, with the norms taken over $n\le M$:
\begin{enumerate}
    \item $\displaystyle f(n)\le n^{1/2}$,
    \item $\displaystyle \left\lVert\frac{f(n)}n\right\rVert_1\le\exp\left((1+o(1))\frac{K}{\log(K^2)}\right)$,
    \item $\displaystyle \lVert f(n)\rVert_1\le M\exp\left((1+o(1))\frac{K}{\log(K^2)}\right)$,
    \item $\displaystyle \left\lVert\frac{f(n)^2}n\right\rVert_1\le\exp\left((1+o(1))\frac{K^2}{2(\log(K^2))^2}\right)$,
    \item $\displaystyle \lVert f(n)^2\rVert_1\le M\exp\left((1+o(1))\frac{K^2}{2(\log(K^2))^2}\right)$,
    \item $\displaystyle \left\lVert\frac{j(n)(\tau_r*f)(n)f(n)}n\right\rVert_1\ll_r\exp\left((1+o(1))\frac{K^2}{2(\log(K^2))^2}\right)$,
\end{enumerate}
where $r\ge1$ is fixed, $\tau_r$ is the $r$-fold divisor function, and $j(n)=\prod_{p\mid n}(1+10p^{-1/2})$. The $o(1)$ term in part~(6) may depend on $r$.
\end{lem}

\begin{proof}
On the support of $f$, we have $f(p)\le K\le p^{1/2}$ for sufficiently large $M$, which proves (1). By the prime number theorem and partial summation,
\[
\sum_p\frac{f(p)}p\le(1+o(1))\frac{K}{\log(K^2)},\qquad
\sum_p\frac{f(p)^2}p\le(1+o(1))\frac{K^2}{2(\log(K^2))^2}.
\]
Both upper bounds follow by summing over all primes in the supporting interval. Extending the sums in (2) and (4) to the corresponding Euler products gives the stated estimates. Parts (3) and (5) follow from $n\le M$. For (6), the Euler product has local factors
\[
1+\frac{j(p)(r+f(p))f(p)}p.
\]
On the support of $f$, we have $j(p)=1+O(K^{-1})$, and $\sum_p f(p)/p=o(K^2/(\log(K^2))^2)$. Taking logarithms and using the same prime-sum bounds proves (6).
\end{proof}

Define
\[
Q_0=\prod_p\left(1+\frac{f(p)^2}p\right),\qquad
Q_1=\prod_p\left(1+\frac{f(p)^2}p+\frac{f(p)}p\right).
\]

\begin{lem}
\label{lem:resonator-sums}
Fix $A>0$ and suppose that $q\le M^A$. As $M\to\infty$, the following estimates hold uniformly in $q$, $\chi$, and the choice of $B$:
\begin{enumerate}
    \item $\displaystyle \sum_{nu\le M}\frac{f(u)f(nu)}{nu}=Q_1(1+o(1))$,
    \item $\displaystyle \sum_{n\le M}\frac{f(n)^2}n\le Q_0$,
    \item $\displaystyle \frac{Q_1}{Q_0}=\exp\left((1+o(1))\frac{K}{\log(K^2)}\right)$,
    \item $\displaystyle \sum_{n\le M}\frac{|\Lambda_\chi(n)|f(n)}n\ll K\log_2 M$,
    \item $\displaystyle \sum_p\sum_{m\ge1}\frac{|\Lambda_\chi(p^m)|f(p)}{p^m}\ll K\log_2 M$,
    \item $\displaystyle \sum_{nu\le M}\frac{f(u)f(nu)}{nu}\log n\ll Q_1K\log_2 M$,
    \item \label{eq:res-sum-7} $\displaystyle \sum_{nu\le M}\frac{f(u)f(nu)}{nu}(\log n)^2\ll Q_1K(\log M)\log_2 M$.
\end{enumerate}
\end{lem}

\begin{proof}
Following the arguments of \cite[Lemma~7.2]{Junxian}, we know that the unrestricted sum in (1) equals $Q_1$, since $nu$ is squarefree whenever $f(nu)\ne0$. Put $\alpha=(\log K)^{-3}$. By Rankin's trick,
\[
\frac1{Q_1}\sum_{nu>M}\frac{f(u)f(nu)}{nu}
\le M^{-\alpha}\prod_p
\frac{1+(f(p)^2+f(p))p^{-1+\alpha}}{1+(f(p)^2+f(p))/p}.
\]
On the supporting interval, $p^\alpha-1=\alpha\log p\bigl(1+O((\log K)^{-1})\bigr)$. Extending the prime sums to the full interval and using partial summation gives
\[
\sum_p\frac{f(p)^2\log p}{p}\le \frac{K^2}{\log(K^2)}+O\left(\frac{K^2}{(\log(K^2))^2}\right),
\qquad
\sum_p\frac{f(p)\log p}{p}\ll K\log_2 M.
\]
Consequently, using $\log(K^2)=\log_2 M+\log_3 M$, where $\log_3 M=\log\log\log M$, we find that the logarithm of the Rankin bound is at most
\[
-c\frac{\log M\log_3 M}{(\log_2 M)^4}
\]
for some absolute constant $c>0$ and all sufficiently large $M$. This proves (1) uniformly. Part (2) follows directly from the Euler product for $Q_0$.

For (3), we have $f(p)^2/p\le(\log(K^2))^{-2}$ on the support of $f$. Hence
\[
\log\frac{Q_1}{Q_0}
=\sum_p\log\left(1+\frac{f(p)}{p+f(p)^2}\right)
=(1+o(1))\sum_p\frac{f(p)}p.
\]
Over the full supporting interval, the prime number theorem gives
\[
K\sum_{K^2\le p\le\exp((\log K)^2)}\frac1{p\log p}
=(1+o(1))\frac{K}{\log(K^2)}.
\]
The primes dividing $q$ contribute at most
\[
K\sum_{\substack{p\mid q\\p\ge K^2}}\frac1{p\log p}
\le\frac{\log q}{K(\log(K^2))^2}
=o\left(\frac{K}{\log(K^2)}\right)
\]
uniformly for $q\le M^A$. The contribution from $B$, if it lies in the interval, is at most $1/(K\log(K^2))$. This proves (3).

Part (5) follows from $|\Lambda_\chi(p^m)|\le\log p$ and the bound
\[
\sum_p\frac{f(p)\log p}{p-1}\ll K\log_2 M.
\]
Part (4) follows by restricting to $m=1$ and $p\le M$, since $\Lambda_\chi$ is supported on prime powers and $f$ on squarefree integers. For (6), extending the sum to all $n,u$ and writing $\log n=\sum_{p\mid n}\log p$ gives the upper bound
\[
Q_1\sum_p\frac{f(p)\log p}{p+f(p)^2+f(p)}\ll Q_1K\log_2 M.
\]
Finally, part~\eqref{eq:res-sum-7} follows from (6) and $(\log n)^2\le(\log M)\log n$ for $n\le M$.
\end{proof}

\begin{rek}
In Case~I, we take $M=\lfloor\exp(a\sqrt{\log T})\rfloor$ with $a = a(A) >0$ sufficiently small. Then $q\le(\log T)^A$ implies $q\le M$ for all sufficiently large $T$. In Case~II, we take $M=\lfloor T^\vartheta\rfloor$ with $\vartheta=\delta/8$. Since $q\le T^{\delta/2}$, we have $q\le M^{5}$ for all
sufficiently large $T$.
\end{rek}

\section{Proof of the main theorems}
\label{sec:proof-main}

We retain the notation of Section~\ref{sec:resonator} and take $x_n=\chi(n)f(n)$ and $y_n=\overline{x_n}$ for $n\le M$. Both sequences are supported on squarefree integers coprime to $qB$. 
For the choices of $M$ below, we first prove the moment asymptotics on $[T_1,T_2]$, namely,
\begin{equation}\label{eq:final-moment-asymptotics}
\begin{aligned}
S_0(T_1,T_2)&=(1+o(1))\frac{T}{2\pi}\mathcal L Q_0,\\
S(T_1,T_2)&=(1+o(1))\frac{T}{4\pi}\mathcal L^2Q_1.
\end{aligned}
\end{equation}

\subsection{Resonator length and error estimates of \texorpdfstring{$S(T_1,T_2)$}{S} and \texorpdfstring{$S_0(T_1,T_2)$}{S0}}\label{subsection:resonation length}

\begin{itemize}
\item \textbf{Case I:} Fix $A>0$ and take
\[
1\le q\le(\log T)^A,\qquad M=\lfloor\exp(a\sqrt{\log T})\rfloor,
\]
where $a=a(A)>0$ is sufficiently small. We also take $B=B(q,R_0)$ as in Theorem~\ref{thm:6.4}.

\item \textbf{Case II:} Fix $0<\delta\le 1/2$, and take
\[
1\le q\le T^{\delta/2},\qquad
M=\lfloor T^\vartheta\rfloor,\qquad
\vartheta=\delta/8.
\] 
In this case, we take $B=1$. Since $\delta/2+2\vartheta=3\delta/4<1$, we have $qM^2\le T^{3\delta/4}\le T/(2\pi)$ for sufficiently large $T$, which gives the size conditions of Theorem~\ref{thm:6.4} with $A=1$.
\end{itemize}
\noindent In both cases, $M\le T$, $\mathcal L\asymp\log T$, and $q\le M^{A'}$ for some fixed $A'>0$. The resonator estimates therefore apply uniformly. For $a_n=x_n$ or $y_n$, Lemma~\ref{lem:resonator-norms} gives
\[
\left\lVert\frac{a_n}{n}\right\rVert_1\le M^{o(1)},\qquad
\lVert a_n\rVert_1\le M^{1+o(1)},\qquad
\lVert a_n\rVert_\infty\le M^{1/2}.
\]
Substituting these bounds, we find that the error in Theorem~\ref{thm:S0-uniform} is $O_\varepsilon(\mathcal L^2M^{3/2+\varepsilon+o(1)})$. Using $\log(qMT)\ll\mathcal L$, the errors in \eqref{eq:theorem-6.1-main} of Theorem \ref{thm:6.1} apart from $\mathcal E$ and $\mathcal E_{\overline{\chi}}$ are
\begin{equation}\label{eq:final-common-errors}
O_\varepsilon\left(
M^{1+o(1)}(qT)^{1/2+\varepsilon}
+\mathcal L^4T^\varepsilon M^{3/2+o(1)}
+\mathcal L^5(qT)^{1/2}M^{3/2+o(1)}
\right).
\end{equation}
All $o(1)$ terms are uniform in the conductor and in the choice of $B$.

In Case~I, the above errors are $o(T)$ for sufficiently small fixed
$\varepsilon>0$. Theorem~\ref{thm:6.4}  gives
\[
|\mathcal E|+|\mathcal E_{\overline{\chi}}|
\ll_{A,\varepsilon}
q^{1+\varepsilon}T e^{-c\sqrt{\log T}}M^{3/2+o(1)} = o(T),
\]
upon using $q\le(\log T)^A$ and choosing $a$ sufficiently small in terms of $A$ and $c$. The threshold for $T$ is ineffective.

In Case~II, Theorem~\ref{thm:6.4} gives
\[
|\mathcal E|+|\mathcal E_{\overline{\chi}}|
\ll_{\delta,\varepsilon}
q^{1+\varepsilon}T^{1-\delta+\varepsilon}M^{2+\delta+\varepsilon+o(1)}.
\]

Substituting $q\le T^{\delta/2}$ and $M\le T^\vartheta$, the exponent of $T$ in the above bound for $|\mathcal E|+|\mathcal E_{\overline{\chi}}|$ is at most $1-\delta/2+(2+\delta)\vartheta$, up to $O(\varepsilon)+o(1)$. In the remaining error terms, the largest exponent is at most $1/2+\delta/4+3\vartheta/2$, up to the same losses. This comes from $(qT)^{1/2}M^{3/2+o(1)}$ in \eqref{eq:final-common-errors}. With $\vartheta=\delta/8$ and $0<\delta\le1/2$, these exponents are bounded by $1-3\delta/16$ and $1/2+7\delta/16$, respectively. Taking $\varepsilon$ sufficiently small in terms of $\delta$ gives a power saving in each error.

\subsection{Evaluation of \texorpdfstring{$S_0(T_1,T_2)$}{S0}}

The character factors in Theorem~\ref{thm:S0-uniform} cancel, giving $x_m y_m=f(m)^2$ and $(\Lambda_\chi*x)(m)y_m=(\Lambda_{\overline{\chi}}*y)(m)x_m=(\Lambda*f)(m)f(m)$. Squarefree support and Lemma~\ref{lem:resonator-sums} then give
\[
\sum_{m\le M}\frac{(\Lambda*f)(m)f(m)}m
=\sum_p\frac{f(p)\log p}{p}\sum_{\substack{u\le M/p\\(u,p)=1}}\frac{f(u)^2}{u}
\ll Q_0K\log_2 M.
\]
For the diagonal sum, Rankin's trick with $\alpha=(\log K)^{-3}$ gives
\begin{align}
\frac{1}{Q_0}\sum_{m>M}\frac{f(m)^2}{m}
&\le M^{-\alpha}\prod_p\frac{1+f(p)^2p^{-1+\alpha}}{1+f(p)^2/p}\\
&\le M^{-\alpha}\prod_p\frac{1+(f(p)^2+f(p))p^{-1+\alpha}}{1+(f(p)^2+f(p))/p}
=o(1).
\end{align}
The second inequality follows from the monotonicity of $(1+bp^\alpha)/(1+b)$ for $b\ge0$ (noting that $f(p)^2p^{-1} \le (f(p)^2+f(p))p^{-1}$), and the last bound is the Rankin estimate in Lemma~\ref{lem:resonator-sums}(1). Thus \[
\sum_{m\le M}\frac{f(m)^2}{m}= Q_0 - \sum_{m> M}\frac{f(m)^2}{m} = (1+o(1))Q_0.
\]
Since $\int_{T_1}^{T_2}\log(qt/(2\pi))\,dt=T\mathcal L+O(T)$ and $K\log_2 M=o(\mathcal L)$, Theorem~\ref{thm:S0-uniform} gives the first asymptotic in \eqref{eq:final-moment-asymptotics}.

\subsection{Evaluation of \texorpdfstring{$S(T_1,T_2)$}{S}}

Let $\mathcal{M}_1$ and $\mathcal{M}_2$ denote the first and second main terms in \eqref{eq:theorem-6.1-main}. By the preceding error estimates, $S(T_1,T_2)=\mathcal{M}_1-\mathcal{M}_2+o(T).$ Again, the character factors cancel by the identities in Section~\ref{sec:resonator}. 

At $\log(qT/(2\pi))$, the polynomials $P_1$ and $P_2$ are $O(\mathcal L)$ and $\mathcal L^2+O(\mathcal L)$, respectively. Also, $\sum_{mk=n}\Lambda(m)\log k\le(\log n)^2$. Lemma~\ref{lem:resonator-sums}(6)--(7), together with $\log M\le\mathcal L$, therefore gives
\[
\mathcal{M}_1=\frac{T}{2\pi}\mathcal L^2 (1+o(1))Q_1+O\bigl(TQ_1\mathcal L(1+K\log_2 M)\bigr)
=(1+o(1))\frac{T}{2\pi}\mathcal L^2Q_1.
\]

We next evaluate $\mathcal{M}_2$. With $L_v = \log(\frac{qT}{\pi v})$, its quadratic term comes from $u=1$ and is
\begin{equation}\label{eq:quadratic term M2}
    \frac{T}{4\pi}\sum_{sv\le M}\frac{f(s)f(sv)}{sv}L_v^2.
\end{equation}
The condition $(v,q)=1$ is automatic for a nonzero summand. Since $v\le M\le T$, we have $L_v=O(\mathcal L)$ and $|L_v^2-\mathcal L^2|\ll\mathcal L(1+\log v)$. Applying Lemma~\ref{lem:resonator-sums}(6) with $(n,u)=(v,s)$ shows that \eqref{eq:quadratic term M2} equals
\begin{equation}\label{eq:final-left-quadratic}
\frac{T}{4\pi}\mathcal L^2(1+o(1))Q_1 +O\left(TQ_1\mathcal L(1+K\log_2 M)\right) =(1+o(1))\frac{T}{4\pi}\mathcal L^2Q_1.
\end{equation}

For the remaining terms in $\mathcal M_2$, namely, the contributions from $\mathcal{A}(u)L_v$ and $\mathcal{B}(u)$, we put
\[
w(u)=\sum_{su\le M}\frac{f(su)}{su} \sum_{\substack{sv\le M\\(v,uq)=1}}\frac{f(sv)}{v}.
\]
Every nonzero summand has $s,u,v$ squarefree and pairwise coprime. Extending the sums over $s$ and $v$ and using multiplicativity gives
\begin{equation}\label{eq:final-left-weight}
w(u)\le \frac{f(u)}{u}\prod_{p\nmid u} \left(1+\frac{f(p)^2}{p}+\frac{f(p)}{p}\right) \le Q_1\frac{f(u)}{u}.
\end{equation}
Thus only squarefree $u$ coprime to $q$ contribute. Furthermore, we put
\[
U_j=\sum_p\frac{f(p)(\log p)^j}{p}\quad(j=1,2).
\]
Recall from Lemma~\ref{lem:6.8} that
\[
W_1(q)=\sum_{p\mid q}\frac{\log p}{p-1},\qquad
W_2(q)=\sum_{p\mid q}\frac{p(\log p)^2}{(p-1)^2}.
\]
Splitting the sums at  $y=\max(3,\log(q+3))$, we use partial summation below $y$ and $\sum_{p\mid q}\log p\le\log q$ above $y$ to obtain $W_1(q)\ll \log_2 T$ and $W_2(q)\ll (\log_2 T)^2$ for both conductor ranges. On the other hand, by Lemma~\ref{lem:resonator-sums} and the prime support of $f$,
\[
U_1\ll K\log_2 M,\qquad U_2\le(\log K)^2U_1.
\]

On squarefree integers, $\mathcal A(u)$ is supported on $u=1$ and the primes, with $|\mathcal A(1)|\ll \log_2T$ and $|\mathcal A(p)|\ll\log p$ by Theorem~\ref{thm:6.4}. Hence \eqref{eq:final-left-weight} gives
\begin{equation}\label{eq:A(u)}
    \sum_u w(u)|\mathcal A(u)|\ll Q_1(\log_2T+U_1).
\end{equation}

We now estimate $\mathcal B(u)$ for squarefree $u$ coprime to $q$.
Write 
\[
\mathcal B(u)=\sum_{k\mid u}\mu(k)F_u(k),
\]
where $F_u(k)$ is the summand in Theorem~\ref{thm:6.4} without multiplying by $\mu(k)$, with $h=u/k$, namely
\[
F_u(k) = \left(\frac12(\log k)^2+\left(\log 2+C_1(h,qk)\right)\log k+C_0(h,qk)+(\log 2)C_1(h,qk)-\frac{(\log 2)^2}{2}\right)
\]

\subsubsection{\textbf{Case $u=1$.}}
The only divisor is $k=1$, so
\[
\mathcal B(1)=F_1(1)
=C_0(1,q)+(\log 2)C_1(1,q)-\tfrac12(\log 2)^2.
\]
Using $W_1(q)\ll \log_2T$
and $W_2(q)\ll (\log_2T)^2$ gives $|\mathcal B(1)|\ll (\log_2T)^2$.

\subsubsection{\textbf{Case $u>1$.}}
For the remaining cases, $u>1$. Since $\sum_{k\mid u}\mu(k)=0$, we have
\[
\mathcal B(u)=\sum_{k\mid u}\mu(k)\bigl(F_u(k)-F_u(1)\bigr).
\]
To compute the difference, use $\log h=\log u-\log k$ and
$W_j(qk)=W_j(q)+W_j(k)$ for $j=1,2$. Since $h$ is squarefree and $(h,qk)=1$, we also have
\[
C_h-D_{h,qk} =(\log h)^2-\sum_{p\mid h}\frac{p(\log p)^2}{p-1}.
\]
Substituting into the definition of $F_u(k)$ and collecting terms gives
\begin{align}
F_u(k)-F_u(1)
&=-\frac12\bigl(\log k+W_1(k)\bigr)^2 +\bigl(1-\gamma_E-\log 2-W_1(q)\bigr) \bigl(\log k+W_1(k)\bigr)\\
&\quad+\sum_{p\mid k}
\left(\frac{p}{p-1}+\frac{3p}{2(p-1)^2}\right)(\log p)^2.
\end{align}
In the last line, the first term comes from removing the primes dividing $k$ from the sum over $p\mid h$, and the second comes from $\tfrac32 W_2(k)$.

Since $k$ is squarefree, we may write
\[
\log k+W_1(k)=\sum_{p\mid k}a_p,\qquad
a_p=\frac{p\log p}{p-1}.
\]
Thus
\[
-\frac12\bigl(\log k+W_1(k)\bigr)^2
=-\frac12\sum_{p\mid k}a_p^2
-\sum_{\substack{p<r\\pr\mid k}}a_pa_r.
\]
Combining the first sum with the other single-prime terms gives
\[
F_u(k)-F_u(1)
=\sum_{p\mid k}b_p-\sum_{\substack{p<r\\pr\mid k}}a_pa_r,
\]
where
\[
b_p=-\frac12a_p^2
+(1-\gamma_E-\log 2-W_1(q))a_p
+\left(\frac{p}{p-1}+\frac{3p}{2(p-1)^2}\right)(\log p)^2.
\]
Interchanging the sums over divisors and primes, we obtain
\begin{align}
\mathcal B(u) =\sum_{p\mid u}b_p
  \sum_{\substack{k\mid u\\p\mid k}}\mu(k) -\sum_{\substack{p<r\\pr\mid u}}a_pa_r
  \sum_{\substack{k\mid u\\pr\mid k}}\mu(k).
\end{align}
Since both inner sums of $\mathcal{B}(u)$ above have the same form, we let $d=p$ in the first and $d=pr$ in the second. Writing $k=de$, we have $e\mid u/d$ and $(d,e)=1$ because $u$ is squarefree. Hence
\[
\sum_{\substack{k\mid u\\d\mid k}}\mu(k) =\mu(d)\sum_{e\mid u/d}\mu(e) =
\begin{cases}
\mu(d),& d=u,\\
0,& d<u.
\end{cases}
\]
Consequently, a single-prime term survives only when $u=p$, and a cross term survives only when $u=pr$.

\begin{itemize}
\item \textbf{Case $u=p$ is prime.}
We have $\mathcal B(p)=F_p(1)-F_p(p)$. Setting $k=p$ in the formula for the difference and using $W_1(q)\ll \log_2T$ gives
\[
|\mathcal B(p)|\ll \log_2T\log p+(\log p)^2.
\]

\item \textbf{Case $u=pr$ with $p<r$.}
Since $p$ and $r$ are proper divisors of $u$, both single-prime
terms have zero total M\"obius weight. The cross term has $d=pr=u$, so its M\"obius weight is $\mu(pr)=1$. Hence
\[
\mathcal B(pr)=-a_pa_r =-\frac{p\log p}{p-1}\frac{r\log r}{r-1}\ll(\log p)(\log r).
\]
\end{itemize}

Finally, by \eqref{eq:final-left-weight}, the contributions from
$u=1$, primes, and products of two distinct primes satisfy
\begin{equation}\label{eq:B(u)}
   \sum_u w(u)|\mathcal B(u)| \ll Q_1\bigl((\log_2T)^2+U_1\log_2T+U_2+U_1^2\bigr). 
\end{equation}

In both conductor ranges, we have $U_1=o(\mathcal L)$ and $U_2=o(\mathcal L^2)$. Since $L_v=O(\mathcal L)$, the combined contribution of the terms involving $\mathcal A(u)$ and $\mathcal B(u)$ is $o(T\mathcal L^2Q_1)$ by \eqref{eq:A(u)} and \eqref{eq:B(u)}. Combining this with
\eqref{eq:final-left-quadratic}, we obtain
\[
\mathcal M_2=(1+o(1))\frac{T}{4\pi}\mathcal L^2Q_1.
\]
Subtracting this from $\mathcal M_1$ gives the second asymptotic
in \eqref{eq:final-moment-asymptotics}.

\subsection{The quotient \texorpdfstring{$S(T_1,T_2)/S_0(T_1,T_2)$}{S} and the final lower bound}

By our choice of $T_1$ and $T_2$, we have $[T_1,T_2]\subseteq[T,2T]$. Under RH for $L(s,\chi)$, the weights $|X(\rho)|^2$ are nonnegative, so \eqref{eq:final-moment-asymptotics} gives
\begin{equation}\label{eq:final-moment-ratio}
\max_{\substack{L(\rho,\chi)=0\\T\le\Im(\rho)\le2T}} |L'(\rho,\chi)| \ge \max_{\substack{L(\rho,\chi)=0\\T_1\le\Im(\rho)\le T_2}} |L'(\rho,\chi)| \ge \frac{|S(T_1,T_2)|}{S_0(T_1,T_2)} = (1+o(1))\frac{\mathcal L}{2}\frac{Q_1}{Q_0}.
\end{equation}
By Lemma~\ref{lem:resonator-sums}(3), it follows that
\[
\frac{Q_1}{Q_0} =\exp\left((1+o(1))\frac{K}{\log(K^2)}\right),\qquad \frac{K}{\log(K^2)} =(1+o(1))\sqrt{\frac{\log M}{\log\log M}}.
\]
By \eqref{eq:final-moment-ratio} and the fact that $\log\mathcal L=o(K/\log(K^2))$, the two choices of $M$ give
\[
\log\frac{|S(T_1,T_2)|}{S_0(T_1,T_2)}=
\begin{cases}
(\sqrt{2a}+o(1))\left(\dfrac{\log T}{(\log\log T)^2}\right)^{1/4}, & \text{Case I},\\[4mm]
(\sqrt{\vartheta}+o(1))\sqrt{\dfrac{\log T}{\log\log T}}, & \text{Case II},
\end{cases}
\]
where $a$ is the constant chosen in Case~I and $\vartheta=\delta/8$ in Case~II of Section \ref{subsection:resonation length}. 

This proves Theorems~\ref{thm:unif-ZFR} and \ref{thm:unif-QRH}, with an ineffective threshold in Case I. For a fixed primitive $\chi$ of conductor $q\ge 1$, the conductor conditions hold for sufficiently large $T$, giving Corollaries~\ref{cor:fixed-ZFR} and \ref{cor:fixed-QRH}.

\begingroup
\raggedright
\bibliographystyle{abbrv}
\bibliography{references}
\endgroup

\end{document}